\documentclass[11pt]{amsart}
\usepackage{graphicx} 
\usepackage{amsmath}
\usepackage{amsfonts, amssymb, amsthm, mathtools}
\usepackage{geometry}
\usepackage{hyperref}
\usepackage{enumitem}
\usepackage{tikz-cd}
\usepackage[percent]{overpic}
\usepackage[dvipsnames]{xcolor}
\usepackage[margin=1cm, font=small, labelfont=bf]{caption}
\usepackage{calligra}

\theoremstyle{plain}
\newtheorem{theorem}{Theorem}[section]
\newtheorem{lemma}[theorem]{Lemma}
\newtheorem{proposition}[theorem]{Proposition}
\newtheorem{corollary}[theorem]{Corollary}
\newtheorem*{utheorem}{Theorem}
\newtheorem{definition}[theorem]{Definition}

\theoremstyle{remark}
\newtheorem{remark}[theorem]{Remark}

\newcommand{\td}{\widetilde}

\newcommand{\eps}{\varepsilon}
\newcommand{\C}{\mathbb{C}}
\newcommand{\R}{\mathbb{R}}
\newcommand{\D}{\mathbb{D}}
\newcommand{\HH}{\mathbb{H}}
\newcommand{\Z}{\mathbb{Z}}
\newcommand{\Sg}{\text{S}_{g,n}}
\newcommand{\Tg}{\mathcal{T}_{g,n}}
\newcommand{\Mg}{\mathcal{M}_{g,n}}
\newcommand{\ML}{\mathcal{ML}}

\newcommand{\Te}{\mathcal{T}_{\varepsilon}}
\newcommand{\dT}{d_{\mathcal{T}}}
\newcommand{\CP}{\mathbb{CP}^1}
\newcommand{\al}{\alpha}
\newcommand{\F}{\mathcal{F}}
\newcommand{\ld}{\lambda}

\newcommand{\T}{\mathcal{T}}
\newcommand{\Ld}{\Lambda}
\newcommand{\cA}{\mathcal{A}}
\newcommand{\ct}{\mathcal{T}}

\DeclareMathOperator{\gr}{gr}
\DeclareMathOperator{\im}{Im}

\DeclareMathOperator{\dev}{dev}
\DeclareMathOperator{\Gr}{Gr}
\DeclareMathOperator{\PSL}{PSL}
\DeclareMathOperator{\SO}{SO}

\newcommand{\pz}{\partial_z}
\newcommand{\pzb}{\partial_{\bar{z}}}

\title{\textbf{Density of integer grafting on punctured surfaces}}
\author{Sufaid Saleel}
\date{}
\begin{document}

\begin{abstract}
 
 We extend Gupta's 2014 asymptoticity result to punctured surfaces by showing that any grafting ray in $\mathcal{T}_{g,n}$ determined by a compactly supported, maximal, uniquely ergodic measured lamination on a finite-type punctured surface is asymptotic to a Teichm\"uller ray. As a consequence, Baba-Gupta's 2015 result generalizes to specific complex projective structures on a punctured surface: if a holonomy fiber $\mathcal{P}_{\rho}$ contains a complex projective structure $C$ that is obtained by grafting a punctured hyperbolic surface along a compactly supported lamination, then its projection is dense in the moduli space $\mathcal{M}_{g,n}$. Finally, we generalize Goldman's result to punctured surfaces, which states that every complex projective structure on a punctured surface $S$ with Fuchsian holonomy is obtained by grafting the standard Fuchsian hyperbolic structure on $S$ along a unique lamination consisting of weighted simple closed curves and arcs joining punctures. 
  
\end{abstract}

\maketitle

%--------------------------------------------------------------------
\section{Introduction}
%--------------------------------------------------------------------

The Teichm\"uller space of genus $g$ (denoted by $\mathcal{T}_g$) is the space of all marked hyperbolic structures on a closed oriented genus $g$ surface. The Teichm\"uller space is also the universal cover of the moduli space (denoted by $\mathcal{M}_g$), which is the space of all hyperbolic structures on the closed genus $g$ surface. Given a hyperbolic surface $X$, grafting along a simple closed curve $\gamma$ is the process of cutting the surface along $\gamma$ and inserting a Euclidean cylinder of length $t$ in that place to obtain a new conformal structure, which we denote by $\gr_{t\gamma}(X)$. This procedure can be extended to geodesic laminations, which are closed subsets of the surface consisting of a disjoint union of simple geodesics. As we increase the length of the Euclidean regions being inserted, we get a ``ray" (in the Teichm\"uller space) of conformal structures on our surface (for details, see Section 2).

 Given a measured lamination $\lambda$, which is a geodesic lamination with a transverse measure, we can also define a Teichm\"uller ray based at $X$ in the direction of $\lambda$ to be a ``ray" (in the Teichm\"uller space) of conformal structures on our surface obtained by ``stretching" the metric in one direction (determined by the quadratic differential corresponding to $\ld$) and shrinking it in the orthogonal direction. A measured lamination is said to be \textit{maximal} if its complementary regions are ideal triangles, and it is called \textit{uniquely ergodic} if the transverse measure is unique up to scaling. We denote the space of measured laminations by $\mathcal{ML}$.

The comparison of grafting rays and Teichm\"uller rays has been considered by D\'iaz and Kim in \cite{diaz2012asymptotic}, and by Choi, Dumas, and Rafi in \cite{choi2012grafting}. Later, in \cite{gupta2014asymptoticity}, Gupta proved the following result:

\begin{utheorem}[Gupta]
    If $X\in \mathcal{T}_g$, and $\ld$ is a maximal, uniquely ergodic lamination on $X$, then there exists $Y \in \mathcal{T}_g$ such that the grafting ray determined by $(X,\ld)$ is asymptotic to the Teichm\"uller ray determined by $(Y,\ld)$.
\end{utheorem}

Like $\mathcal{T}_g$ and $\mathcal{M}_g$, we can also define the Teichm\"uller space and the moduli space of genus $g$ with $n$ punctures, which we denote by $\Tg$ and $\Mg$, respectively. In the hyperbolic metric, we assume (throughout this paper) that punctures behave like cusps, i.e., the area of the surface remains finite; the distance from any point on the surface to the puncture is infinite. On punctured hyperbolic surfaces, we usually consider \textit{compactly supported} laminations, i.e., laminations that are supported on a compact subsurface $X_0 \subset X$, away from the punctures. We denote the space of compactly supported measured laminations by $\mathcal{ML}_0$. We say that a compactly supported lamination on a punctured hyperbolic surface is \textit{maximal} if the complementary regions are ideal triangles and once-punctured ideal monogons. 

We extend Gupta's asymptoticity theorem to finite-type punctured oriented surfaces via the following theorem.

\begin{theorem}
\label{thm:asymptotic}
    Let $X \in \mathcal{T}_{g,n}$ and $\lambda$ be a compactly supported, maximal, uniquely ergodic lamination on $X$. Then
there exists $Y \in \Tg$ such that the grafting ray determined by $(X, \lambda)$
is asymptotic to the Teichm\"uller ray determined by $(Y, \lambda)$.
\end{theorem}

The proof of Gupta's theorem involves constructing quasiconformal maps of small dilatation from sufficiently grafted surfaces along the grafting ray to singular flat surfaces lying along a common Teichm\"uller ray. First, the grafted surface is broken into finitely many Euclidean rectangles and pentagons. We have a corresponding decomposition of the singular flat surface. If the rectangles are taken to be sufficiently ``thin" and ``long" in the hyperbolic metric, then after grafting, they are almost conformal to Euclidean rectangles (of the same Euclidean height and width). The grafted pentagonal pieces are also mapped to Euclidean rectangles via maps that are almost conformal except at a small simply connected region. After gluing these maps between different pieces, we get a map from the grafted surface to the corresponding singular flat surface, which is quasiconformal with small dilatation away from finitely many simply connected regions. An analytic result then helped to extend this map to a map that is quasiconformal (with small dilatation) on the whole surface. For more details, see Section 4 of \cite{gupta2014asymptoticity}. 

The proof of Theorem \ref{thm:asymptotic} follows the same technique of decomposing the surface into suitable pieces and constructing quasiconformal maps from these pieces to suitable pieces on the corresponding singular flat surface. We can divide a punctured surface into rectangles, pentagons, and truncated once-punctured monogons. The key argument then is to construct a quasiconformal map with small dilatation from the truncated once-punctured monogon $U$ to a punctured Euclidean cone $\hat U$ with cone angles $\pi$ in such a way that it is compatible on the boundary of the polygons with the other maps that are already constructed by Gupta. Specifically, we find an isometry between $U$ and $\hat U$ that sends horizontal lines on $\tilde U$ to almost horizontal lines on $\td {\hat U}$. We then interpolate this map with the existing map on $\partial U$, and finally, we use a cut-off function to fix some error terms appearing in the expression. 

Let $\mathcal{ML}_0$ inherit the restriction of the Thurston measure from $\mathcal{ML}$. Theorem \ref{thm:asymptotic} paired with Veech's result (see \cite{veech1986teichmuller}) yields the following result.

\begin{corollary}
\label{thm:density_grafting}
For any $X\in \Tg$ and almost-every $\ld \in \mathcal{ML}_0$, the projection of the grafting ray $\left\{ \pi\!\left(\gr_{t\lambda} X\right) \mid t \ge 0 \right\}$ is dense in $\Mg$.
    
\end{corollary}

In the same paper \cite{gupta2014asymptoticity}, Gupta also proved that the set of $2\pi$-graftings of $X$ of any hyperbolic surface along multicurves is dense in the moduli space. Once we have Theorem \ref{thm:asymptotic}, the result immediately follows in the context of punctured surfaces as well. We present the result in an even more general setting in the discussion below.

Given an oriented connected surface $S$, a complex projective structure on $S$ is a maximal atlas of charts into $\CP$ with the transition maps in $\text{PSL}(2,\C)$. A projective structure is equivalently given as a pair of an immersion $dev: \td S \to \CP$ (called the developing map) and a homomorphism $\rho: \pi_1(S) \to \text{PSL}(2,\C) $ such that $\dev$ is $\rho$-equivariant. Every projective structure has an underlying complex structure induced by $\CP$. Denote the space of projective structures on $S$ by $\mathcal{P}(S)$. We also have the notion of ``projective grafting" (see Section 2.2.2), which produces a new projective structure on $S$ from an existing hyperbolic structure $X$ and a measured lamination $L$ on $X$, such that the underlying complex structure is the same as $\gr_L X$. Thurston proved that this process is reversible, i.e., we have the homeomorphism $\Gr: \mathcal{T}(S) \times \mathcal{ML} \cong \mathcal{P}(S)$. Hence, any projective structure $C$ is obtained by grafting a hyperbolic structure $X$ along a measured lamination $L$ on $X$, which we call Thurston coordinates and denote it by $C=(X,L)$.  In Proposition 3.10 of \cite{ghosh2025meromorphic}, Ghosh and Gupta proved that any projective structure on a punctured surface is uniquely obtained by projective grafting a hyperbolic surface along a measured lamination. Thus, we have the Thurston coordinates on punctured surfaces as well.

The projective grafting operation can also be defined on projective structures along ``admissible" multicurve, with the weight on each component being a multiple of $2\pi$. A loop $\ell$ is admissible on a projective surface $C$ if the lift of $\ell$ to the universal cover embeds into $\CP$ by the developing map, and $\rho( \ell)$ is loxodromic. We record the straight-forward generalization of  Theorem 1.3 of Baba-Gupta \cite{baba2015holonomy} to projective structures on a punctured surface obtained by grafting along a compactly supported lamination:

\begin{proposition}
    \label{thm:general_case}
    Let $C$ be a complex projective structure on a punctured surface $S$ given by $C=(X,L)$ in the Thurston coordinates, where $L$ is compactly supported. For every $\eps>0$, if a compactly supported measured lamination $M$ on $X$ is sufficiently close to $L$ in $\mathcal{ML}$, then for every sufficiently large $t>0$, there is an admissible multicurve $N$ on $C$ such that,
    \[ \dT(\gr_{2\pi N}(C),\gr_{2\pi tM}(X)) < \eps 
    \]
    where $\dT$ denotes the Teichm\"uller metric. 
\end{proposition}

The proof is identical to the original argument by Baba-Gupta. We roughly discuss the main idea: If we take a thin train track neighborhood of $L$ on $X$, then each branch of the train track gets mapped into a ``round" cylinder in $\CP$ through the developing map. The Euclidean metric on the round cylinders induces a Euclidean metric on each branch and, in turn, induces a Euclidean metric on the train track neighborhood. We then find a ``generic" lamination $M$ contained in the same train track neighborhood and approximate $tM$ by $L +N$, where $N$ is a multicurve carried by the same train track. Due to a result by Baba (see \cite{Baba_2015}), any loop inside a sufficiently thin train track is admissible; hence, $\Gr_{2\pi N}(C)$ is well defined. Then, almost conformal maps from the grafted train tracks on $\Gr_{2\pi N}(C)$ to the grafted train tracks on $\Gr_{2 \pi tM}(X)$ are constructed, which are modified slightly near the boundary so that they can be glued to the isometry of the complementary regions.  

From Corollary \ref{thm:density_grafting} and Proposition \ref{thm:general_case}, the next theorem follows immediately.

\begin{theorem}
\label{thm:holonomy_fiber}
    Let $\rho: \pi_1(S) \to \PSL(2,\C)$ be such that the holonomy fiber $\mathcal{P}_{\rho}$ contains at least one surface $C$ that is given by $(X,L)$ in the Thurston coordinates, where $L$ is compactly supported. Then $\mathcal{P}_{\rho}$ projects onto a dense set in $\Mg$.
\end{theorem}

\begin{remark}
\label{rem: fixed_structure}
    In fact we prove a slightly stronger result. Let $\mathcal{P}_{\rho}^\circ \subset \mathcal{P}_{\rho}$ denote the set of all complex projective structures obtained by $2\pi$-grafting along multicurves a projective structure $C =(X,L)$ (in the Thurston coordinates) where $L$ is compactly supported. Then $\mathcal{P}_{\rho}^\circ$ is dense in $\Mg$. It is noteworthy that for elements of $\mathcal{P}_{\rho}^\circ$, the projective structure is fixed near a neighborhood of the punctures (induced by a hyperbolic cusp), i.e., without changing the projective structure near the punctures, we can still go close to all points in $\Mg$. 
\end{remark}

We don't know yet whether this theorem holds true for an arbitrary holonomy fiber. In Section 5.3, we mention why our method does not carry forward naturally to that case. 

In \cite{goldman1987projective}, Goldman proved that any $\CP$ structure on a closed surface with a Fuchsian holonomy is obtained by grafting the standard Fuchsian structure on $S$ along a unique lamination consisting of simple closed curves with weights being multiples of $2\pi$. We generalize this result to projective structures on a punctured surface:

\begin{theorem}
\label{thm:Goldman}
    Every complex projective $C$ on $S$ with a Fuchsian holonomy $\rho: \pi_1(S) \to \PSL(2,\R) \subset \PSL(2,\C)$ is obtained by grafting the standard Fuchsian (hyperbolic) structure $X$ on $S$ along a unique lamination $L$ consisting of weighted simple closed curves and arcs joining punctures. 
\end{theorem}

Our proof of the theorem adapts the general strategy of Baba's proof of Goldman's theorem (see Section 5 of \cite{baba2020thurston}) from closed surfaces to finite-type punctured surfaces. One of the key lemmas in Baba's proof states that if $\ell$ is a leaf of $L$, then the image of a lift of $\ell$ under the bending map is a geodesic connecting different points of the limit set of $\text{Im}(\rho)$. For the punctured case, we prove the same lemma for the additional case where $\ell$ is an arc joining two punctures and also slightly modify the proof for compactly supported leaves due to the existence of parabolic isometries. Finally, we give a boundary-map argument to show that the weights on the leaves of the lamination are indeed multiples of $2\pi$.

\subsection*{AI disclosure} No LLMs or AI tools were used during the preparation of this paper.

\subsection*{Acknowledgments}
The author is deeply grateful to his advisor, Subhojoy Gupta, for suggesting this problem, for many enlightening discussions, and for his constant guidance and encouragement throughout the preparation of this paper.

%--------------------------------------------------------------------
\section{Preliminaries}
%-------------------------------------------------------------

\subsection{Geodesic Lamination and conformal grafting}

 \subsubsection{Geodesic Lamination}
 A \textit{geodesic lamination} on a hyperbolic surface is a closed subset of the surface consisting of a disjoint union of simple geodesics (called the \textit{leaves} of the lamination). For closed surfaces, a geodesic lamination is called \textit{maximal} if its complementary regions are ideal triangles. A \textit{measured lamination} is a geodesic lamination equipped with a transverse measure $\mu$, i.e., a measure 
 \begin{itemize}
     \item that assigns a positive real number to each transverse arc, which is additive for union of arcs. 
    \item is invariant under sliding along the leaves of the lamination, i.e., moving the arc while keeping its endpoints in the same leaves and keeping it transverse.

 \end{itemize}

 Any geodesic lamination $\lambda$ is a disjoint union of sublaminations $\lambda= \lambda_1 \cup \lambda_2\cup \dots \cup \lambda_m \cup \gamma_1 \cup \dots \cup \gamma_k$, where $\lambda_i$ are minimal components (i.e., each half-leaf is dense in the component) consisting of a Cantor set cross-section of geodesics and $\gamma_j$ are isolated geodesics. 

 A measured lamination is called \textit{uniquely ergodic} if it carries a unique transverse measure (up to scaling),  meaning the intersection of any leaf with a transverse arc behaves consistently regardless of its position. 

 For a punctured hyperbolic surface $X$, we consider laminations that are supported on a compact subsurface $X_0 \subset X$ (throughout this paper, $X_0$ is obtained by removing small horocylic neighborhoods of the punctures from $X$). By a maximal compactly supported lamination on $X$, we mean those laminations for which the complementary regions are ideal triangles (in $X_0$) and punctured monogons (corresponding to each puncture).

 Recall that a simple closed curve $\gamma$ on $X$ is called essential if it is non-contractible (i.e., it does not bound a disk in $X$) and it is non-peripheral (i.e., it does not bound a once-punctured disk). A \textit{multicurve} on $X$ is a finite collection of pairwise disjoint, pairwise non-isotopic essential simple closed curves $\{\gamma_1, \gamma_2, \dots, \gamma_k\}$. A\textit{ weighted multicurve} is a formal linear combination:$$ \Gamma = \sum_{i=1}^{k} w_i \gamma_i $$where each $\gamma_i$ belongs to a multicurve, and each $w_i \in \mathbb{R}_{>0}$ is a positive real number called the weight. 

 We endow the space of measured laminations with the weak* topology, which we denote by $\mathcal{ML}$. The space of weighted multicurves is dense in $\mathcal{ML}$.
 For more details regarding laminations, check \cite{casson1988automorphisms} and \cite{thurston2022geometry}.

%-------------------------------------------------

\subsubsection{Conformal grafting}

\begin{figure}[h]
     \centering
     \begin{overpic}[width=0.5\linewidth ]{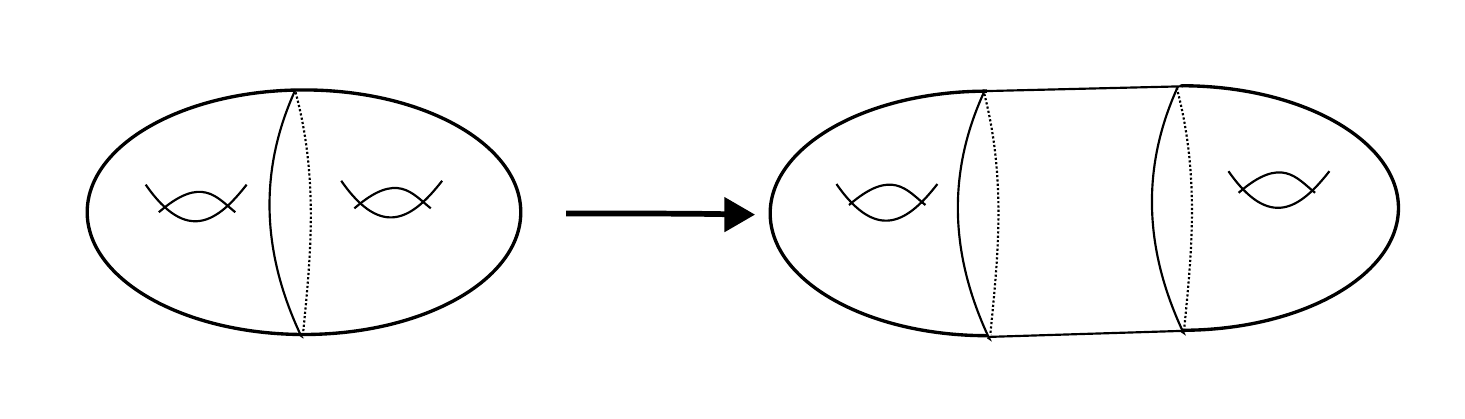}

     \put(19,25){\small $\gamma$}
     \put(65,25){\small $\gamma \times [0,t]$}
     \put(20,0){$X$}
     \put(68,0){$\gr_{t\gamma}(X)$}

     \end{overpic}
     \caption{The Euclidean cylinder $\gamma \times [0,t]$ being inserted in place of $\gamma$ in the hyperbolic surface $X$}
     \label{fig:grafting}
 \end{figure}

%-----------------------------------------------
 Given a Riemann surface $X \in \mathcal{T}_g$ and a simple closed hyperbolic geodesic $\gamma$ on $X$, for $t>0$, we define the grafting along $t\gamma$ by:

 cutting $X$ along $\gamma$ and then inserting a Euclidean cylinder $\gamma \times [0,t]$ by identifying the two boundaries of the cylinder with the two boundaries of $X \setminus \gamma$ created by cutting along $\gamma$ (see Figure \ref{fig:grafting}). The metric on this surface is partially hyperbolic (on $X \setminus \gamma$) and partially Euclidean (on $\gamma \times [0,t]$), thereby defining a conformal structure on this surface, denoted by $\gr_{t\gamma}X$.

 Let $\mathcal{S}$ denote the set of weighted multicurves. Then we can define grafting along any element of $\mathcal{S}$ by simultaneously grafting along each simple closed curve with their corresponding weights as parameters. Thus, we have the map $\gr : \mathcal{S} \times \mathcal{T}_g \to \mathcal{T}_g$.

 Now $\mathcal{S}$ is dense in $\mathcal{ML}$; therefore, we can define the continuous extension of the above map $\gr: \mathcal{ML} \times \mathcal{T}_g \to \mathcal{T}_g$ (see \cite{thurston2022geometry}, \cite{baba2020thurston}, \cite{dumas2009complex}). In exactly the same way, we can define grafting along simple closed curves, and more generally, along compactly supported laminations on elements of $\Tg$. The construction remains valid since grafting along compactly supported laminations does not interact with the punctures.

 We also define grafting along arcs $\al$ by cutting the surface open along $\al$ and attaching the strip $\R \times [0,t]$ with the two boundaries $\R \times \{0\}$ and $\R \times \{t\}$ identified with the two boundaries created by cutting along $\alpha$. The operation of grafting along arcs is usually called \textit{bubbling}.

 \begin{definition}
     A grafting ray from a point $X \in \Tg$ in the direction of $\ld \in \mathcal{ML}$ is the 1-parameter family $\{X_t \}_{t \ge 0}$, where $X_t = \gr_{t\ld}(X)$.
 \end{definition}

 %----------------------------------------

 \subsection{Complex projective structures and projective grafting}

%------------------------------------------

\subsubsection{Complex projective structures}
 \begin{definition}
    Let $S$ be an oriented surface. A $\CP$-structure $Z$ on S is a maximal atlas 
    \[ Z =\{(U_{\al}, \phi_{\al}) |~ U_{\al} \subset_{\text{open}} S,~ \phi_{\al} : U_{\al} \to \CP \}  
    \]
    such that the transition functions are in $\PSL(2,\C)$, i.e., they are M\"obius transformations.

 \end{definition}

 To every projective structure, we can assign a \textit{development-holonomy pair} $(\dev, \rho)$ and vice versa. Here, the holonomy map is a homomorphism $\rho: \pi_1(S) \to \PSL(2,\C)$ and the developing map is an immersion $\dev: \tilde S \to \CP$ that is $\rho$-equivariant, i.e., $\dev \circ \gamma = \rho(\gamma) \circ \dev$ for all $\gamma \in \pi_1(S)$.

 Note that a projective structure on $S$ also determines a complex structure on $S$ because, except for the case of the Riemann sphere $\CP$ itself, the projective charts are into $\C$, and the transition maps are biholomorphic (as they are in $\PSL(2,\C)$). This induces a forgetful map $\pi : \mathcal{P}(S) \to \mathcal{T}(S)$.

 %--------------------------------------

 \subsubsection{Projective Grafting}
 We have a canonical $\CP$-structure on the grafted surface $\gr_{t\gamma} X$, which we describe below.

 The Riemann surface $X$ has a natural projective structure called the standard Fuchsian structure on $X$. We have $X \cong \HH/ \Gamma_X$ for some Fuchsian group $\Gamma_X$. Then, the local inverses of the projection map $\HH \to \HH/ \Gamma_X \cong X$ give an atlas of charts into $\HH \subset \CP$, and the transition maps are in $\PSL(2,\R) \subset \PSL(2,\C)$ (essentially, the hyperbolic charts also work as projective charts). Thus, every Riemann surface has a Fuchsian (projective) structure. 

 Suppose we have a simple closed curve $\gamma$. The holonomy of the curve is conjugate to $z \mapsto e^\ell z$, where $\ell$ is the hyperbolic length of $\gamma$. For $t <2\pi$, let $\td A_t$ denote a sector of angle $t$ in the complex plane. We have a natural projective structure on the quotient annulus $A_t = \td A_t / \langle z \mapsto e^z \rangle$. Observe that, as a Riemann surface, $A_t$ is just $\gamma \times [0,t]$. We then obtain a projective structure on $\gr_{t\gamma} X$ by gluing the projective structures on $X$ and $A_t$; these structures are compatible since they have the same holonomy around the gluing curves. We denote this resulting projective structure by $\Gr_{t\gamma}X$.

\begin{figure}[h]
     \centering
     \begin{overpic}[width=1\linewidth]{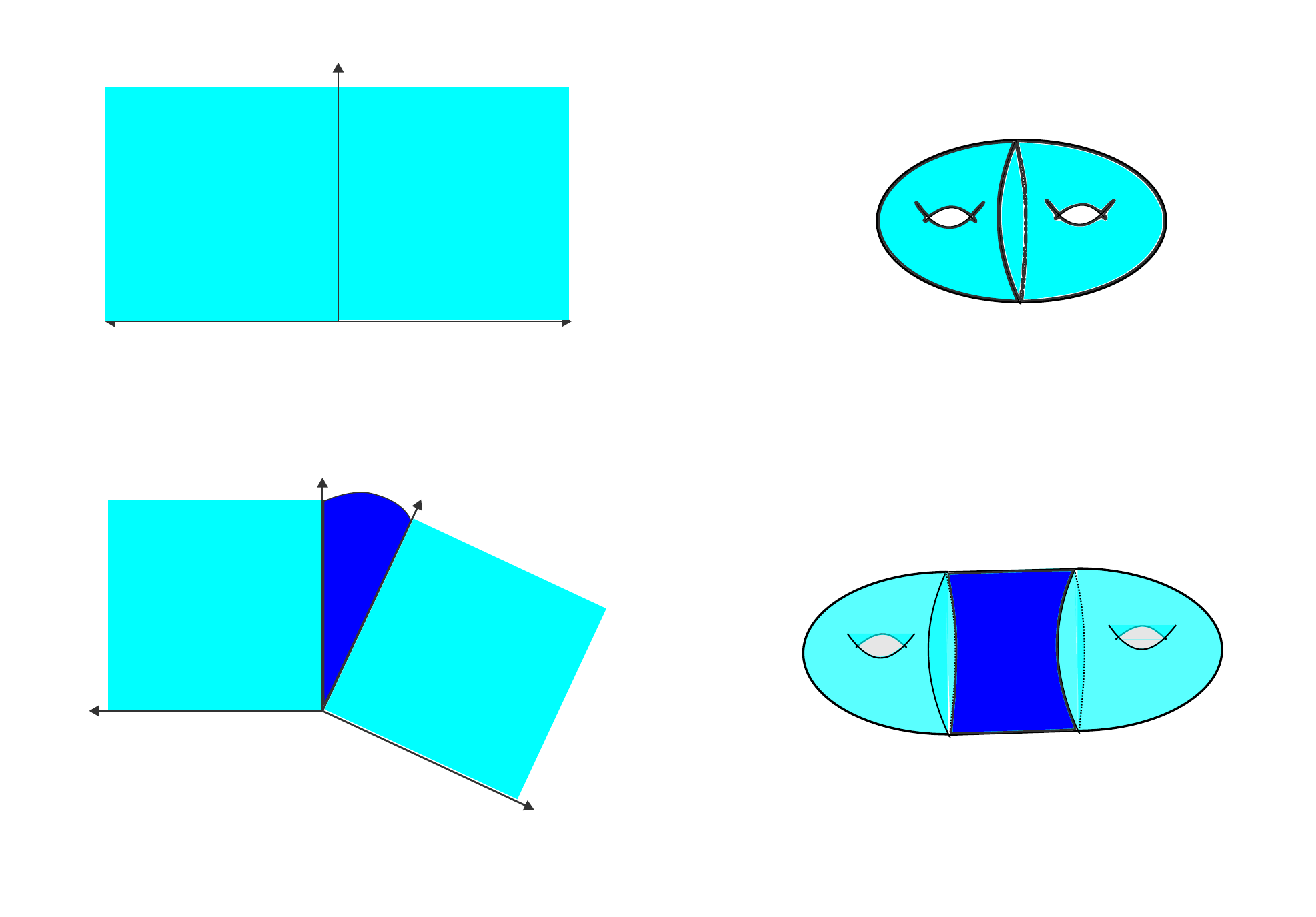}

     \put(76,61){$X$}
     \put(10,66){$\td X$}
     \put(74,10){$\Gr_{t\gamma}X$}
     \put(15,10){$\td {\Gr_{t\gamma}X}$}
     \put(27.2,34.2){$\td A_t$}
     \put(76,29){$A_t$}
        
     \end{overpic}
     \caption{On the left, we have a projective grafting on the universal cover, and on the right we have a projective grafting on the surface. In the universal cover picture, we have just shown one lift, but the sector $A_t$ is glued along all the lifts of $\gamma$.}
     \label{fig:projective_grafting}
 \end{figure}

 In the universal cover, this corresponds to inserting these sectors $\td A_t$ at each of the lifts of $\gamma$. We apply M\"obius transformations to $\td A_t$ and the complementary regions, if necessary, to ensure that they fit together. See Figure \ref{fig:projective_grafting}. 

 For $t>2\pi$, we choose $n \in \mathbb{N}$ sufficiently large so that $t/n < 2\pi$. Then we can define $\Gr_{t\gamma}X$ to be the projective surface obtained by gluing $n$ copies of $A_{t/n}$ end-to-end. Similar to conformal grafting, we can extend this definition of projective grafting to weighted multicurves, and then to measured laminations to get the map 
 $\Gr: \mathcal{ML}(S) \times \mathcal{T}(S) \to \mathcal{P}(S)$. This map is a lift of the conformal grafting map $\gr:\mathcal{ML}(S) \times \mathcal{T}(S) \to \mathcal{T}(S)$ through the forgetful map $\pi: \mathcal{P}(S) \to \mathcal{T}(S)$, i.e., $\pi \circ \Gr = \gr$.

%-------------------------------------------------

\subsubsection{Admissible loops}

Let $C$ be a projective structure on $S$ with development-holonomy pair $(\dev, \rho)$. A loop $\ell$ on $C$ is called \textit{admissible} if $\rho(\ell) \in \PSL(2,\C)$ is loxodromic and  $\dev$ embeds $\td \ell$ into $\CP$, where $\td \ell$ is a lift of $\ell$ to $\td S$.

If a simple loop $\ell$ is admissible, then we can define projective grafting of $C$ along $\ell$ with a weight that is a multiple of $2\pi$ (called $2\pi$-grafting or \textit{integer grafting} of $C$) in the following way: 

As $\rho(\ell)$ is loxodromic, it has two fixed points $\{ p_1,p_2\}$ on $\CP$ and it generates an infinite cyclic group. Quotienting $\CP \setminus \{p_1,p_2\}$ by the cyclic group, we obtain a torus $T_{\ell}$ (called the\textit{ Hopf torus}), with $\ell$ isometrically embedded into it. Finally, we define $\Gr_{2\pi \ell}(C)$ to be the new projective structure obtained by inserting $T_{\ell} \setminus \ell$ in $C$ along $\ell$. For an integer weighted multicurve consisting of admissible loops, we define the grafting by simultaneously grafting along all the loops. Note that $2\pi$-grafting of a projective structure does not change the holonomy. We denote by $\gr_{2\pi \ell}(C)$ the underlying Riemann surface of the projective structure $\Gr_{2\pi \ell}(C)$.

 %--------------------------------------

 \subsubsection{Thurston Metric}

 Any topological disk $U \subset \td S$ that is mapped by $\dev: \td S \to \CP$ to a disk in $\CP$ is called a \textit{round disk}. Note that given any point $p\in \td S$, there exists a \textit{maximal round disk} containing $p$, and $\dev$ is injective on this disk (maximal in the sense of partial ordering with respect to inclusion). Pulling back the Poincar\'e metric of each round disk in \(\CP\) via \(\dev\) and taking the infimum over all maximal round disks containing \(p\) defines a \textit{conformal metric} on \(\td S\) (compatible with the complex structure underlying the projective structure), known as the \textit{projective metric}. Quotienting it by $\pi_1(S)$ yields a conformal metric on the surface, called the \textit{Thurston metric} on the surface. (See \cite{tanigawa1997grafting}).

 \begin{remark}
 \label{rem:Thurston_metric}
     On a grafted surface $\gr_{\ld}(X)$, the Thurston metric behaves as partially hyperbolic (on $X \setminus \ld$) and partially Euclidean (on the newly inserted region); i.e., the length of a curve is the sum of its hyperbolic length and its transverse measure with respect to the lamination $\lambda$ (which is called the \textit{Euclidean length} of the curve). The Thurston metric is the natural metric we consider on all the grafted surfaces throughout this report. 
 \end{remark}

% %--------------------------------------

\subsubsection{Thurston coordinates}

 We have the following important result due to Thurston, whose detailed proof can be found in Kamishima-Tan \cite{kamishima1992deformation}.

 \begin{utheorem}[Thurston]
     The projective grafting map $\Gr: \mathcal{ML}(S) \times \mathcal{T}(S) \to \mathcal{P}(S)$ is a homeomorphism.
 \end{utheorem}

The forward direction is already discussed in the projective grafting section. Given $C= \Gr_{L}(X)$ with holonomy $\rho: \pi_1(S) \to \PSL(2,\C)$, the \textit{bending map} $\beta: \td X \cong \HH^2 \to \HH^3$ is a $\rho$-equivariant map that is $1$-Lipschitz and isometrically embeds \textit{2 strata} (which are open ideal polygonal components of $\HH^2 \setminus \td L$, and \textit{1-strata} (which are leaves of $\td L$) into $\HH^3$. If $L$ consists of only closed geodesics, then $\beta$ essentially ``bends" $\td X$ along $\td L$ by angles given by the weights. If $L$ contains an irrational sublamination, then it can be approximated by multicurves; the bending map is the approximation of the corresponding bending maps of these multicurves.

We now briefly discuss the inverse of this map:

Let $C$ be a projective surface with developing map $\dev:\td C \to \CP$ and holonomy $\rho: \pi_1(S) \to \PSL(2,\C)$. Identifying $\CP$ with the ideal boundary of $\HH^3$, for every maximal disk $U \subset \td C$, we have an associated oriented hyperbolic plane $H_U \in \HH^3$ bounded by $\partial \dev(U)$. Varying $U$ over all maximal round disks in $\td C$, we get a family of oriented planes, and the envelope of this family is called a \textit{pleated plane}, denoted by $Pl(C)$. It is $\pi_1(S)$-invariant; and under the intrinsic path metric on the pleated plane induced from $\HH^3$, it is isometric to $\HH^2$. Quotienting $Pl(C)$ by $\pi_1(S)$ gives the required hyperbolic surface $X \in \mathcal{T}_g$. The locus where the pleated surface plane fails to be totally geodesic forms a geodesic lamination of $Pl(C) \cong \td X$, which descends to a lamination $L$ on $X$. $Pl(C)$ can be thought of as $\HH^2$ bending along $L$, and the exterior dihedral angle (bending angle) defines a transverse measure, recovering $L \in \mathcal{ML}$. 

The \textit{collapsing map} $\kappa: C\to X$ is the 1-Lipschitz (with respect to the Thurston metric on $C$ and the hyperbolic metric on $X$) map that recovers the hyperbolic surface from $C$ by collapsing the grafted regions. If $L$ consists of multicurves, then $\kappa$ acts as the identity on $X \setminus L$ and collapses the Euclidean cylinders $\gamma \times [0,w]$ to $\gamma$ (where $\gamma$ is a component of $L$). For a general lamination, density of multicurves in $\mathcal{ML}$ is used, and the collapsing map is obtained by taking the limit of the collapsing maps corresponding to the sequence of multicurves.

 \subsection{Train Tracks}

\subsubsection{Train track carrying a lamination}
 A \textit{train track} $\tau$ on a surface $S$ is an embedded graph with smooth edges (which we call \textit{branches}) such that each vertex (which we call a \textit{switch}) has degree $3$, the edges are attached ``smoothly'' to each other, at each vertex we have a labeling of incoming and outgoing half-edges, and the complementary regions are not monogons or bigons. A \textit{weighted train track} is a train track with an assignment of non-negative real numbers to each branch such that at each switch, the sum of the weights of the incoming edges is equal to that of the outgoing edges. This constraint  on the weights of the branches at each switch is called ``the switch condition".

We say that a lamination $\ld$ is \textit{carried by} a train track $\tau$ on $S$ if there is a map $\phi: S \to S$ (called the \textit{supporting map}) such that
\begin{itemize}
    \item $\phi (\ld) \subset \tau$,
    \item $\phi$ is homotopic to the identity map $id: S \to S$,
    \item the restriction of the differential $d\phi_p$ to the tangent line to $\ld$ at $p$ is nonzero for every $p \in \ld$.
\end{itemize}

For a detailed discussion on train tracks, see \cite{penner1992combinatorics}.

\subsubsection{Train track neighborhood}

A \textit{train track neighborhood} of a lamination is a union of rectangles glued along their horizontal edges such that 
 \begin{itemize}
     \item the leaves of the lamination are inside these rectangles;
     \item the leaves of the lamination are flowing from one horizontal edge to another and ``almost" parallel to the vertical sides of the rectangle. (This is how we define the ``horizontal" and ``vertical" sides of such rectangles);
     \item If we collapse each rectangle by making its width zero, we get a train-track on the surface. 
 \end{itemize}

A train track neighborhood is essentially a thickened train track carrying the lamination. Sometimes we consider these thickened train tracks, as described above, without initially having a lamination inside them. We call them a \textit{fat train track}.

 \begin{figure}[h]
     \centering
     \includegraphics[width=0.4\linewidth, angle =-90]{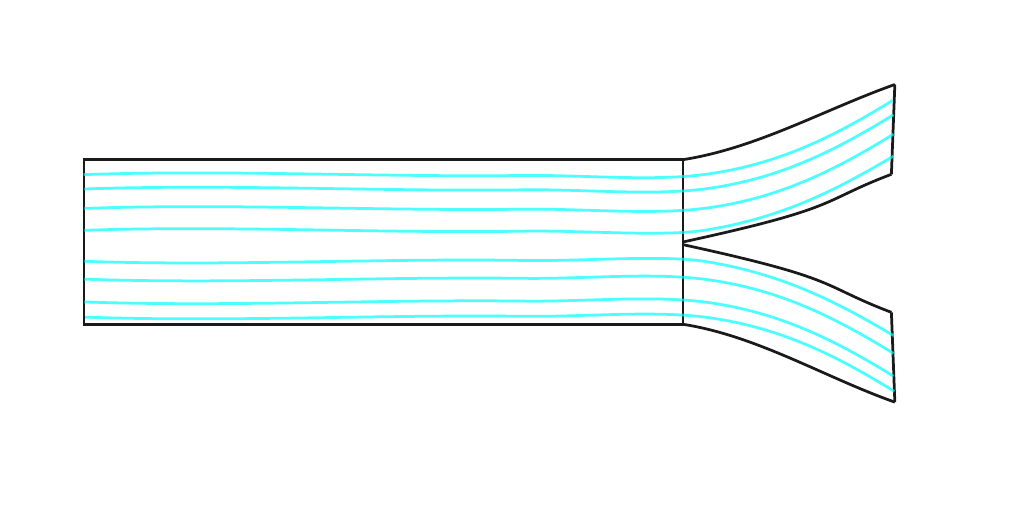}
     \caption{Local model of a fat train track at a switch}
     \label{fig:placeholder}
 \end{figure}

\subsubsection{Nearly straight train tracks}

Let $X,Y$ be metric spaces with distance functions $d_X, d_Y$, respectively. Let $\phi: X \to Y$ be a continuous map. Then,
\begin{itemize}
    \item $\phi$ is called an $A$-bilipschitz map (for $A \ge 1$) if $\frac{1}{A} d_X(p,q) < d_Y(\phi(p),\phi(q)) < Ad_X(p,q)$, for all $p,q \in X$.
    \item $\phi$ is called a $B$-rough isometry if $d_X(p,q)-B < d_Y(\phi(p), \phi(q)) < d_X(p,q) +B$, for all $p,q\in X$.
\end{itemize}

\begin{definition}
    Let $\gamma_1$ and $\gamma_2$ be two simple geodesics on a hyperbolic surface $X$. If they intersect at a point $p$, then define $\angle_p (\gamma_1, \gamma_2) \in [0,\pi/2]$ to be the acute, undirected angle between $\gamma_1,\gamma_2$ at $p$. For arbitrary geodesic laminations $\ld_1,\ld_2$ on $X$, we define $\angle_X (\ld_1,\ld_2) := \sup_p \angle_p (\gamma_1, \gamma_2)$ where $p$ varies over all intersection points of $\ld_1,\ld_2$, and $\gamma_1, \gamma_2$ are leaves of $\ld_1, \ld_2$, respectively, intersecting at $p$. 
\end{definition}

\begin{definition}
    For $\eps >0, w>0$, a fat train track on a hyperbolic surface is $(\eps, w)$-nearly straight if 
    \begin{itemize}
        \item each branch is smoothly $(1+\eps)$-rough isometric to some Euclidean rectangle of height at least $w$;
        \item for any horizontal edges of branches meeting at a switch point, the angle between the edges is less than $\eps$
    \end{itemize}
 Here, the height of a rectangle is the distance between the two opposite horizontal edges.  
\end{definition}

The usefulness of considering nearly straight fat train tracks is illustrated in the next lemma (Lemma 3.3 of \cite{baba2015holonomy}). 

\begin{lemma}
    Let $T$ be a fat train track on a hyperbolic surface. Let $\mu,\nu$ be laminations carried by $T$. For any $\eps >0$, there exist $\delta >0$ such that if $T$ is $(\delta, \eps)$-nearly straight, then $\angle_X(\mu,\nu) < \eps $.
\end{lemma}

In other words, if a fat train track is sufficiently narrow and straight, any laminations carried by it are forced to run almost perfectly parallel to one another. We will see that this condition ensures admissibility of loops contained inside the fat train track. 

\subsubsection{Circular train tracks and Euclidean metric}

In this section, we briefly review the theory on circular train tracks on projective surfaces. For a comprehensive treatment, we direct the reader to \cite{Baba_2015}. 

\begin{definition}
    A\textit{ round cylinder }$\mathcal{A}$ is a topological cylinder embedded in $\CP$, bounded by two disjoint round circles $c_1,c_2$ on $\CP$. Note that there is a unique geodesic $e$ in $\HH^3$ that is orthogonal to the hyperbolic planes bounded by $c_1,c_2$ in $\HH^3$. We call $e$ the \textit{core} of $\mathcal{A}$. Since $|\text{Fix}(e)|=2$,  $\CP \setminus \text{Fix}(e)$ is biholomorphic to a bi-infinite Euclidean cylinder, $\mathcal{A} \subset \CP \setminus \text{Fix}(e) $ has a natural Euclidean metric. Note that $\mathcal{A}$ is foliated by circles on $\CP$ orthogonal to $e$, which we call the horizontal foliation of $\cA$. 
\end{definition}

\begin{definition}
    Suppose two round cylinders $\cA_1$ and $\cA_2$ are adjacent, i.e., they share a common circle as a boundary component $\ell$ . If the cores of them are the same, then we call them \textit{concentric round cylinders}. If the endpoints of the cores of $\cA_1$ and $\cA_2$ are at most $\eps$ distance apart on the hyperbolic plane in $\HH^3$ with boundary $\ell$, then we say $\cA_1$ and $\cA_2$ are $\eps$-nearly concentric.  
\end{definition}

\begin{definition}
    Let $R$ be a topological rectangle with some projective structure on it. We say that $R$ is \textit{supported on a round cylinder} $\mathcal{A}$ if $\dev$ maps $R$ into $\mathcal{A}$ such that, 
    \begin{itemize}
        \item the vertical edges of $R$ are embedded in $\cA$ and are transversal to the horizontal foliation of $\cA$,
        \item the horizontal edges of $R$ are immersed into the boundary circles of $\cA$.
    \end{itemize}

    Furthermore, We say that $R$ is a \textit{circular rectangle} if the images of the vertical edges (under the developing map) are orthogonal to the horizontal foliation of $\cA$. We say that $R$ is $(\eps,K)$-nearly circular if the core of $\cA$ has length at least $K$, and the images of the vertical edges of $R$ (under the developing map) intersect the horizontal foliation of $\cA$ at an angle in the range $(\frac{\pi}{2}-\eps, \frac{\pi}{2}]$. The pullback of the horizontal foliation on $\cA$ induces a horizontal foliation on $R$.
\end{definition}

\begin{definition}
\label{def:admissible_traintrack}
    A fat train track $\ct$ on a projective surface is \textit{supported on round cylinders} (or admissible) if all of its branches are supported on round cylinders. It is called a \textit{circular} train track if all of its rectangular branches are circular. We say that it is $(\eps, K)$-nearly circular (or simply nearly circular when the context is clear) if all the branches are $(\eps,K)$-nearly circular and round cylinders supporting adjacent branches are $\eps$-nearly concentric. 
\end{definition}

Fat train tracks on a projective structure supported on round cylinders are extremely important in the sense that any loop carried by such a train track is admissible on that projective surface, meaning we can graft along such a loop (Lemma 7.2 of \cite{Baba_2015}). The next theorem by Baba asserts that if we have a projective structure $C$ given by $C= (X,L)$ in the Thurston coordinates, and we have a thin and sufficiently long train track (equivalently, $(\eps,K)$-nearly straight train track) on $X$, then we can "lift" it to a nearly circular train track on $C$. This approach sidesteps the complicated projective metric or the Thurston metric, and confines the attention to purely Euclidean metric on the fat train track on $C$  that we introduced earlier. 

\begin{utheorem}[Baba {\cite[Theorem 3.15]{baba2015holonomy}}]
\label{thm:circular_traintrack}
For every $\eps >0$ and $K>0$, there is $\delta >0$ such that given a projective structure $C =(X,L)$ and a $(\delta,K)$-nearly straight fat train track $T =\{ R_i\}$ on $X$ carrying $L$, there is a fat train track $\ct =\{ \mathcal{R}_i\}$ on $C$, which descends to $T$ under the collapsing map $\kappa: C\to X$, up to $\eps$-small isotopy of horizontal edges, such that,
\begin{enumerate}
    \item if $R$ and $\mathcal{R}$ are corresponding branches of $T$ and $\ct$ ,respectively, then
    \begin{enumerate}
        \item $\mathcal{R}$ is supported on a round cylinder on $\CP$ and the core of the round cylinder has length $\eps$-close to the height of the branch $R$,
        \item each horizontal leaf of $\mathcal{R}$ has length $\eps$-close to the weight of $L$ on $R$;
        
    \end{enumerate}
    \item $\ct$ is $(\eps,K)$-nearly circular. 
\end{enumerate}
    
\end{utheorem}

%--------------------------------------------------------------------
\section{ A train track decomposition of the grafted surface, and the corresponding singular flat surface}
%--------------------------------------------------------------------

\subsection{Train track decomposition}
\begin{figure}[h]
     \centering
     \includegraphics[width=0.3\linewidth]{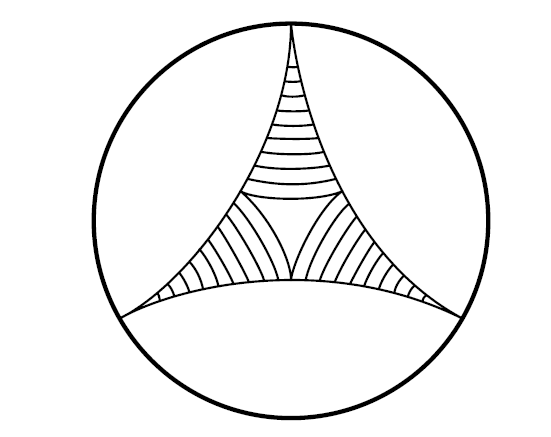}
     \caption{Partial horocyclic foliation on an ideal triangle}
     \label{fig:horocyclic_foliation}
 \end{figure}

 Suppose we have a maximal, uniquely ergodic lamination $\lambda$ supported on $X_0 \subset X$. We can associate a singular transverse horocyclic foliation described below, which we denote by $\F$. The complementary regions of $\lambda$ in $X_0$ are ideal hyperbolic triangles. Each ideal triangle has a partial foliation by horocyclic arcs belonging to horocycles tangent to each of the three ideal vertices (see Figure \ref{fig:horocyclic_foliation}). This partial foliation can be extended to form a foliation of the whole triangle with a 3-pronged singularity at the center of the triangle (see Thurston \cite{thurston1998minimal}). Now each of these foliations of the triangle can be extended to form the foliation $\F$ with singularities at the center of each ideal triangle. The measure on $\F$ is given by the hyperbolic distance along the leaves of $\ld$.

We choose an oriented segment $\tau$ from a leaf of $\F$ away from its singularities, such that the endpoints of $\tau$ are on the leaves of $\ld$ . We choose $\tau$ so that its hyperbolic length is less than $\epsilon$.

From the construction in Section 4.1.1 in \cite{gupta2014asymptoticity}, we have a train track neighborhood of $\lambda$ consisting of rectangles $R_1,\dots,R_N$ such that their horizontal sides are on the arc $\tau$. 
Denote the train track neighborhood by 
$\Te = R_1 \cup R_2 \cup \dots \cup R_N$. The complementary regions of $\mathcal{T}_{\eps}$ in $X_0$ are ideal hyperbolic triangles truncated by subarcs of $\tau$, which we denote by $T_1,T_2,\dots,T_m$ (let $N$ denote the number of rectangles, $m$ the number of complementary triangles in $X_0$, and $n$ the number of punctures). The next lemma follows from basic hyperbolic geometry.

\begin{lemma}[Lemma 4.2 of  Gupta \cite{gupta2014asymptoticity}]
\label{lem:long,thin_train_track}
    If the hyperbolic length of $\tau$ is sufficiently small, the height of each of the rectangles $R_1,\dots,R_N$ is greater than $1/\epsilon^4$, and the hyperbolic width is less than $\epsilon$.
\end{lemma}

\begin{remark}
    Note that for grafted rectangles, the Euclidean widths (i.e., the supremum of the Euclidean lengths of the leaves of $\mathcal{F}$  inside the rectangle; see Remark \ref{rem:Thurston_metric}) go to infinity as the grafting time $t\to \infty$ since heuristically we are inserting increasingly large Euclidean strips along the leaves of the lamination.
\end{remark}

\begin{figure}[h]
    \centering
    \begin{overpic}[width=0.3\linewidth]{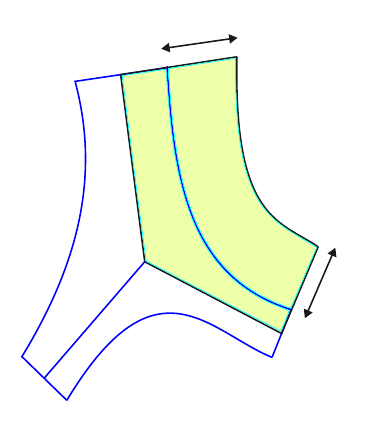}
    \put(45,93){$2$}
    \put(80,30){$2$}
        
    \end{overpic}
    \caption{Initially the pentagon was a $2\pi/3$-sector of the truncated triangle (drawn with blue border). After trimming-and-appending , we now have the thickened pentagon shaded with yellow }
    \label{fig:constructing_pentagons}
\end{figure}

Now we decompose each truncated triangle $T_j$ into three pentagons by joining its centroid to the midpoints of the horocyclic sides using geodesic segments. Each $T_j$ is adjacent to the rectangles of the train tracks. By the preceding remark, for sufficiently grafted surfaces, the rectangles have Euclidean width greater than 4. We thicken the pentagons by trimming subrectangles of Euclidean width 2 from the adjacent rectangles and appending those to the pentagon (see Figure \ref{fig:constructing_pentagons}). We denote the thickened pentagons by $\{P_1,P_2,\dots,P_{3m} \}$. We still denote the trimmed rectangles by $\{ R_1,\dots,R_N \}$. This gives a decomposition of the compact subsurface $X_0$. Let the horocyclic cusp neighborhoods of the punctures be $\{U_1,\dots,U_n \}$. Then we have the following decomposition (which we denote by $\mathcal{D}$) of the surface
\[ X= R_1 \cup \dots \cup R_N \cup P_1\cup \dots \cup P_{3m} \cup U_1 \cup \dots \cup U_n.\]

Here the numbers $2$ and $4$ were chosen for convenience. Other numbers $k,2k$ for $k >2$ would have worked as well.

\subsection{The singular flat surface $\hat X_t$}

For a punctured surface $X \in \mathcal{T}_{g,n}$, the cotangent space of $\mathcal{T}_{g,n}$ at $X$ is the space of all meromorphic quadratic differentials with poles of order at most 1. For any such quadratic differential $q$, we have a canonical singular flat metric on $X$ induced by $|q|$. A zero of $q$ of order $k$ produces a $(k+2)$-pronged singularity with angle $(k+2)\pi$; a simple pole produces a cone point of angle $\pi$. To each of the grafted surfaces on the grafting ray, we can assign a singular flat surface, as shown below.

\begin{figure}[h]
    \centering
    \begin{overpic}[width=0.7\linewidth]{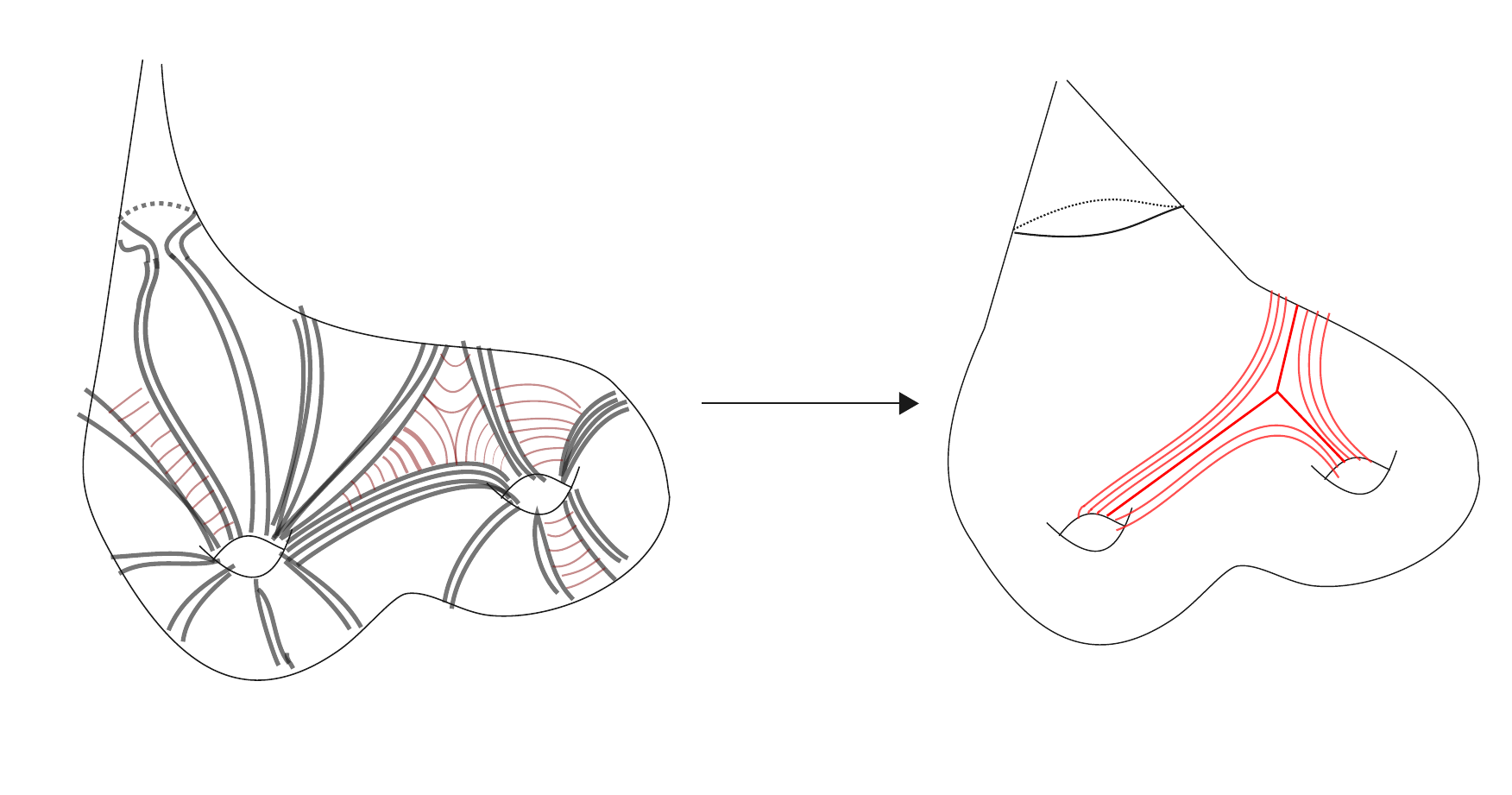}
        
    \end{overpic}
    \caption{We have the corresponding singular flat surface of a grafted surface given on the left. We only show the collapsing of one triangle to a 3-pronged singularity}
    \label{fig:lamination_and_singular_flat_surface}
\end{figure}

Let $X_t = \gr_{t\lambda} X$. Let $\hat{X}_t$ be the singular flat surface
obtained by collapsing the ideal triangle components of $X_t \setminus \lambda$
along the leaves of the foliation $\mathcal{F}$ while preserving the
transverse measure and replacing the hyperbolic cusps with punctured Euclidean cones with cone angle $\pi$. The singularities of the flat metric are the cone points of angle $\pi$ (which correspond to the punctures of the surface $X_t$) and the $3$-pronged singularities (cone points of angle $3\pi$) arising from collapsing each ideal triangle (see Figure \ref{fig:lamination_and_singular_flat_surface}).

On the singular flat surface $\hat X_t$, we have a corresponding decomposition $\mathcal{\hat D}$ given by:

$\hat X = R_1' \cup \dots \cup R_N' \cup \hat S_1 \cup \dots \cup \hat S_{3m} \cup \hat U_1 \cup \dots \cup \hat U_n$.

Here, $R_i', \hat S_j$ are rectangles; they depend on $t$, which we omit by abuse of notation. $\hat U_k$ are Euclidean cones (with cone angle $\pi$) without the cone point.

%--------------------------------------------------------------------
\section{Asymptoticity of the Grafting Ray and the Teichm\"uller ray}
%--------------------------------------------------------------------

We prove Theorem \ref{thm:asymptotic} in this section. For simplicity, we assume that we have a once-punctured surface $X$. (If there is more than 1 puncture, we can treat their horocyclic neighborhoods the same way as we have treated the neighborhood of the only puncture in this section).

We restate Definition 4.9, Lemma 4.18, Corollary 4.19, and Lemma 4.21 from \cite{gupta2014asymptoticity}, all of which hold true in our case as well, and whose proofs follow verbatim since these lemmas only use the local geometry of the rectangles and pentagons, which is identical in both the closed and the punctured case. 

\begin{definition}
\label{def:almost_isometric}
    Let $L$ and $L'$ be two intervals with a metric. Then a homeomorphism $f:L \to L'$ is said to be an $\epsilon$-almost isometry if:
    \begin{enumerate}
        \item $f$ is $C^1$ with dilatation $d$ (the derivative of $f$ when $L$ is parametrized by arclength) that satisfies $|d-1| < \epsilon$.
        \item The lengths of any subinterval of $L$ and its image in $L'$ differ by an additive error less than $\epsilon$.
    \end{enumerate}
\end{definition}

We can extend this definition to 1-manifolds where we say that a map is $\epsilon$-almost isometric if it is so in all the charts. Also, we often use the term ``$\epsilon$-almost isometric" or just "almost isometric" to mean ``$M\epsilon$-almost isometric" maps for some universal constant $M>0$. 

\textbf{Caution:} This condition is defined on 1-dimensional spaces, and it is a slightly stronger version of the earlier defined $B$-rough isometry in the context of nearly straight fat train tracks. 

\begin{lemma}
\label{lem:mapping_Rectangle}
    Let $R$ be one of the rectangles in the train track decomposition. Denote by $W$ the total width of $R$, which is the supremum of the lengths of the leaves $\mathcal{F}\cap R$. We denote by $W_e$ the Euclidean width of $R$, which is the supremum of the Euclidean lengths (see Remark \ref{rem:Thurston_metric}) of the leaves of $\mathcal{F}\cap R$. We may assume that the height $h$ of $R$ and the total width $W$ are greater than 1. Then there exists a height-preserving $(1+C\epsilon)$-quasiconformal map $\bar{f}$ from $R$ to a Euclidean rectangle of width $W_e$ and height $h$ (where $C>0$ is a universal constant).
\end{lemma}

\begin{lemma}
    Let $L$ and $\bar{L}$ be the top and bottom edges of $R$. Then the map $\bar{f}$ constructed in the above lemma is an $\epsilon$-almost isometry on $L$ and $\bar{L}$, and isometric on the other two sides.
\end{lemma}

\begin{lemma}
\label{lem:mapping_Pentagon}
    If the transverse measure of one side of a truncated ideal triangle is $2H$ (to which we are appending a Euclidean rectangle of width $2$ to form the pentagon $P$, i.e, the light blue colored side in Figure \ref{fig:constructing_pentagons}), then there exists a quasiconformal map $f$ from $P$ to a Euclidean rectangle of height $2H$ and width $2$, such that:

    \begin{enumerate}[label=\roman*)]
         \item $f$ is height-preserving.
        \item On the top and bottom sides, $f$ is $\epsilon$-almost isometric.
        \item The quasiconformal distortion is $1+O(\epsilon)$ on points of $P$ outside of a $D=\ln{(1/\epsilon)}$ neighborhood of the $2\pi/3$-angled vertex of $P$.
        
    \end{enumerate}
       
\end{lemma}

From these lemmas, we have the following maps (see Section 4.5 of \cite{gupta2014asymptoticity} for details; we have retained the same notation).

\[
  h_i \circ f_i^R \colon R_i \longrightarrow R_i' \subset \hat{X}_t
  \qquad \text{and} \qquad
  f_j^P \colon P_j \longrightarrow \hat{S}_j.
\]

for $i= 1,2,\dots,N$, and $j=1,2,\dots,3m$. These maps are isometric on the vertical edges and $\varepsilon$-almost isometric
on the horizontal edges, and they agree on the $1$-skeleton of the decomposition $\mathcal{D}$.

Let $U$ be the truncated horocycle neighborhood of the puncture, and $\hat{U} \subset \hat{X}_t$
be a singular flat cone with cone angle $\pi$ (without the cone point). In the following subsections, we will construct an almost conformal map $\Phi \colon U \to \hat{U}$ that is compatible with the maps on the adjacent rectangles and pentagons.

\subsection{Geometry of the Monogonal Piece}

\begin{figure}[h]
    \centering
    \begin{overpic}[width=0.7\linewidth]{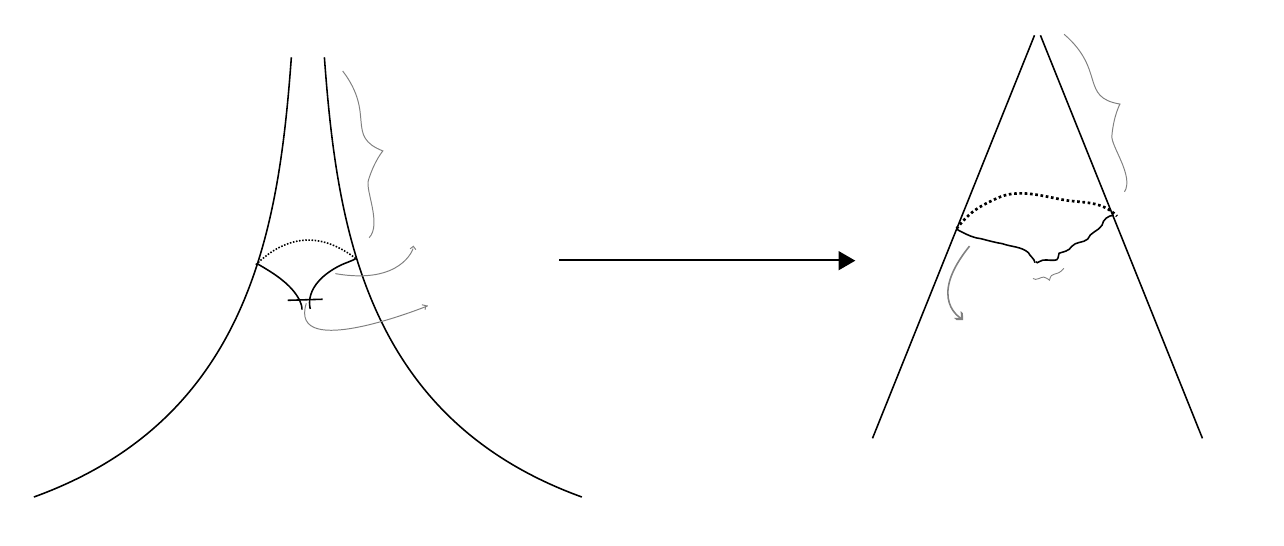}

    \put(32.5,24){\tiny $\alpha$}
    \put(33.5,19){\tiny $\beta$}
    \put(31,31){\footnotesize $U$}

    \put(81.5,18.5){\tiny $\hat \beta$}
    \put(89,34){\footnotesize $\hat U$}
    \put(75.5,16){\tiny $\hat \alpha$}
    \put(20.2,18.8){\scriptsize $\tau$}

    \end{overpic}
    \caption{mapping the truncated monogonal piece to the corresponding Euclidean piece}
    \label{fig:mapping_monogon}
\end{figure}

The ideal punctured monogon is truncated by the transversal arc $\tau$ (see the first diagram in Figure \ref{fig:mapping_monogon}). Let $\alpha$ be the geodesic leaf in $\lambda$ bounding the monogon region $U$, and let
$\beta \subseteq \tau$ be the remaining boundary component of $U$, so that
\[
  \partial U = \alpha \cup \beta.
\]
Note that $\alpha$ is the vertical side of a rectangular branch $R_i$, and
$\beta \subset \tau$ is a concatenation of the horizontal edges of the decomposition.

Let $\hat{\alpha} = h_i \circ f_i^R(\alpha)$ (for some $i\in \{1,2,\dots,N\}$), and similarly $\hat{\beta}$ is the
image of $\beta$ under the maps $h_j \circ f_j^R$ and $f_k^P$ for suitable $j\in \{1,2,\dots,N\}, k \in \{1,2,\dots,3m\}$ (see Figure \ref{fig:mapping_monogon}).  Since all these
maps agree on the $1$-skeleton of the decomposition $\mathcal{D}$, we obtain a well-defined map
\[
  g : \alpha \cup \beta \longrightarrow \hat{\alpha} \cup \hat{\beta},
\]
where
\[
  g\big|_{\alpha} = h_i \circ f_i^R\big|_{\alpha},
  \qquad
  g\big|_{\beta} =
  \begin{cases}
    h_j \circ f_j^R\big|_{\beta} \\
    f_k^P\big|_{\beta}
  \end{cases}
  \quad \text{for suitable } j, k.
\]
Hence, $g$ is isometric on $\alpha$ and $\varepsilon$-almost isometric on $\beta$.

Arc-length parametrize both $\alpha \cup \beta$ and $\hat{\alpha} \cup \hat{\beta}$.
Then Definition \ref{def:almost_isometric} (Definition~4.9 from Gupta \cite{gupta2014asymptoticity}) applies, and we get
\[
  |g'(x) - 1| = O(\varepsilon) \quad \text{on } \beta.
\]

%--------------------------------------------------------------------

\subsection{Asymptotic Expansions}

%--------------------------------------------------------------------

Identify $U$ with $\HH/(z \sim z+1)$ and identify $\hat{U}$ with $\HH/(z \sim z+1)$ via the respective uniformizations as cusps. Concretely, we have conformal maps $\phi_U : U \to \HH/(z \sim z+1) $ and $\phi_{\hat U}: \hat U \to \HH/(z \sim z+1)$. (Caution: All the calculations coming up are purely complex analytic, and $\HH \subset \C$ is considered purely as a domain in $\C$; we don't consider any hyperbolic metric here). 

We now have a conformal map $f \colon U \to \hat{U}$ given by $ f =\phi_{\hat U}^{-1} \circ \phi_U$. Lift it to the map $\tilde{f} \colon \HH \to \HH$. Also, lift the map $g \colon S^1 \to S^1$ (on the boundary circles of the respective annular coordinates) to $\tilde{g} \colon \R \to \R$. We have $\td f(z+1)=\td f(z)+1$ and $\td g(x+1)= \td g(x)+1$.

\begin{lemma}
\label{lem:f_tilde_expansion}
We have $\tilde{f}(z) = z + b + O\!\left(e^{-2\pi \im(z)}\right)$ as
$\im(z) \to \infty$, for some $b \in \C$.
\end{lemma}

\begin{proof}
    Let $u = e^{2\pi iz}$, so that $|u| < 1 \iff \mathrm{Im}(z) > 0$. Since $\td{f}(z+1) = \td{f}(z)+1$, the expression $e^{2\pi i\td{f}(z)}$ is well defined as a function of $u = e^{2\pi iz}$; define
    \[
        h(u) := e^{2\pi i \td{f}(z)}.
    \]
    Since $\td{f}$ maps $\HH$ to $\HH$, we have $\mathrm{Im}(\td{f}(z)) > 0$, hence $|h(u)| = e^{-2\pi\,\mathrm{Im}(\td{f}(z))} < 1$, so $h$ maps $ \D^*$ to $\D^*$. Moreover, $\mathrm{Im}(\td{f}(z)) \to \infty$ as $\mathrm{Im}(z) \to \infty$, i.e., $h(u) \to 0$ as $u \to 0$. By Riemann's removable singularity theorem, $h$ extends holomorphically to $h : \D \to \D$ with $h(0) = 0$.

    \medskip
    \noindent\textit{Injectivity of $h$:} Suppose $h(u_1) = h(u_2)$ for $u_j = e^{2\pi iz_j}$. Then
    \[
        e^{2\pi i\td{f}(z_1)} = e^{2\pi i\td{f}(z_2)}
        \implies \td{f}(z_1) - \td{f}(z_2) \in \Z,
    \]
    say $\td{f}(z_1) = \td{f}(z_2) + n$. Since $\td{f}(z+1) = \td{f}(z)+1$, this gives $\td{f}(z_1) = \td{f}(z_2+n)$. As $\td{f}$ is a homeomorphism of $\HH$, we get $z_1 = z_2 + n$, hence $u_1 = e^{2\pi iz_1} = e^{2\pi iz_2} = u_2$. Thus $h$ is injective.

    \medskip
    Since $h$ is injective and holomorphic on $\D$ with $h(0) = 0$, the origin is a simple zero, so we may write
    \[
        h(u) = u\,\varphi(u),
    \]
    where $\varphi : \D \to \C$ is holomorphic and $\varphi(0) = h'(0) \neq 0$.

    \medskip
    \noindent\textit{The expansion:} From $h(u) = u\,\varphi(u)$ we get
    \[
        e^{2\pi i(\td{f}(z) - z)} = \varphi(e^{2\pi iz}).
    \]
    Since $\varphi$ is holomorphic and non-vanishing near $0$, the branch of $\log\varphi$ holomorphic near $0$ satisfies
    \[
        \log\varphi(u) = \log\varphi(0) + O(|u|) \quad \text{as } u \to 0.
    \]
    Setting $b := \frac{\log\varphi(0)}{2\pi i}$ and substituting $u = e^{2\pi iz}$, we obtain
    \[
        \td{f}(z) = z + b + O(e^{-2\pi\,\mathrm{Im}(z)}) \quad \text{as } \mathrm{Im}(z) \to \infty. 
    \]
\end{proof}

\begin{lemma}
\label{lem:gtilde_expansion}
We have $\tilde{g}(x) = x + d + \eta(x)$, where $\eta(x),\, \eta'(x) = O(\varepsilon)$.
\end{lemma}

\begin{proof}
    Since $g$ is $\varepsilon$-almost isometric on $\beta$ and isometric on $\alpha$, we have $|g'(x) - 1| = O(\varepsilon)$ on the interior points of $\beta$ and $g'(x)=1$ on the interior points of $\alpha$. Hence $|g'(x) - 1| = O(\varepsilon)$ for all $x$ except for $x \in \alpha \cap \beta$ . Define $h_1(x) = g(x) - x$, so $|h_1'(x)| = O(\varepsilon)$ for all but two points (since $|\alpha \cap \beta|=2$). Its lift satisfies $\td{h_1}(x+1) = \td{h_1}(x)$ and $\td{h}_1'(x) = \zeta(x) = O(\varepsilon)$ a.e. Integration gives $\td{h}_1(x) = d + \eta(x)$ , where $\eta'(x) = \zeta(x) = O(\varepsilon)$ a.e. and $\eta(0) = 0$. Since $\eta$ is $1$-periodic, restricting to $[0,1]$ gives $|\eta(x)| \leq C\varepsilon$ a.e.
\end{proof}

\noindent In particular, we have the following data going into the interpolation:
\begin{itemize}[leftmargin=2em]
    \item $\td{f}(z) = z + b + H(z)$, where $H$ is holomorphic, $1$-periodic, and $H(z) = O(e^{-2\pi\,\mathrm{Im}(z)})$,
    \item $\td{g}(x) = x + d + \eta(x)$ a.e., where $\sup\{|\eta(x)|, |\eta'(x)|\} \leq C\varepsilon$.
\end{itemize}

\subsection{Construction of the Interpolating Map}

Set $f_1(z) := z + b$, the linear part of $\td{f}$, and denote the horizontal strip
\[
    A_Y := \{z \in \C : 0 \leq \mathrm{Im}(z) \leq Y\}.
\]

\subsubsection{Primary Interpolation}

Define $F_0 : A_Y \to \C$ by
\[
    F_0(x+iy) := \left(1 - \frac{y}{Y}\right)\td{g}(x) + \frac{y}{Y}\,f_1(x + iY).
\]
This linearly interpolates between $\td{g}$ at $y=0$ and $f_1|_{y=Y}$ at $y=Y$. Note the periodicity:
\[
    F_0(x+1+iy) = F_0(x+iy) + 1.
\]

\subsubsection{Correcting the Top Boundary}

\begin{figure}[h]
    \centering
    \begin{overpic}[width=0.5\linewidth]{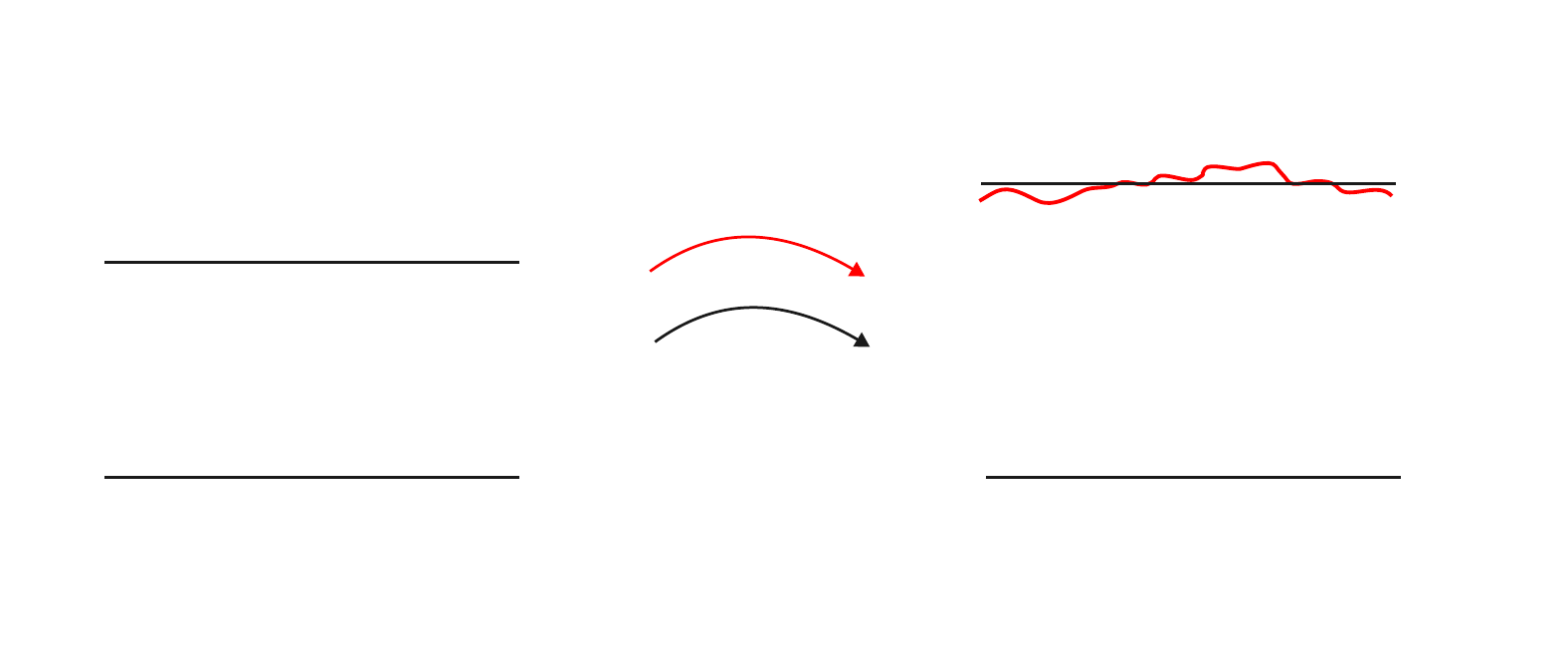}
    \put(15,8){\scriptsize $\mathrm{Im}(z)=0$}
    \put(15,32){\scriptsize $\mathrm{Im}(z)=Y$}
    \put(70,8){\scriptsize $\mathrm{Im}(z)=0$}
    \put(47,30){\tiny $\textcolor{Red}{\td f}$}
    \put(46,20){\tiny $F_0$}
    \put(90,30){\tiny $F_0(x+iY)$}
    \put(69,34){\tiny $\textcolor{Red}{\td f(x+iY)}$}
    
    \end{overpic}
    \caption{In this figure, you can see $F_0$ mapping horizontal lines to horizontal lines, while $\td f$ maps horizontal lines to almost horizontal lines (colored in red)}
    \label{fig:Interpolation}
\end{figure}

The map $F_0$ sends the top edge $\{y = Y\}$ to $\{y = Y + \mathrm{Im}(b)\}$, not to $\td{f}|_{y=Y}$. We correct this with a second map. Define the \emph{error function} $E : \R \to \C$ by
\[
    E(x) :=\td{f}(x - \mathrm{Re}(b) + iY) -F_0(x-\mathrm{Re}(b)+iY) = \td{f}(x - \mathrm{Re}(b) + iY) - (x + iY + i\,\mathrm{Im}(b)) = H(x - \mathrm{Re}(b) + iY),
\]
and extend it to a vertically constant function $E(x+iy) := E(x)$. Note that $E(x+1) = E(x)$.

From Lemma~\ref{lem:f_tilde_expansion}, $H(z) = O(e^{-2\pi\,\mathrm{Im}(z)})$ as
$\mathrm{Im}(z) \to \infty$.

Fix a  small $r > 0$ (independent of $Y$) and $z_0 = x + iY$, the Cauchy estimate gives
\[
    |H'(z_0)| \leq \frac{1}{r} \sup_{z \in B(z_0,\, r)} |H(z)|.
\]
For $z \in B(z_0, r)$, we have $\mathrm{Im}(z) \geq Y - r$, so
\[
    |H(z)| \leq C_1 e^{-2\pi(Y-r)} = C_1 e^{2\pi r} e^{-2\pi Y} =: C_2 e^{-2\pi Y}.
\]
Hence
\[
    |H'(x+iY)| \leq \frac{C_2}{r} e^{-2\pi Y} =: C_3 e^{-2\pi Y}.
\]
Now recall $E(x) = H(x - \mathrm{Re}(b) + iY)$, so applying the above
with $x$ replaced by $x - \mathrm{Re}(b)$:
\[
    |E(x)| \leq C_1 e^{-2\pi Y}, \qquad |E'(x)| \leq C_3 e^{-2\pi Y}
    \quad \text{for all } x \in \mathbb{R}.
\]

\medskip

Fix a small constant $\delta > 0$ independent of $Y$. Choose a smooth cutoff $\rho : [0,\infty) \to [0,1]$ satisfying
\[
    \rho(t) = 1 \text{ for } t \leq \delta/3, \qquad
    \rho(t) = 0 \text{ for } t \geq 2\delta/3, \qquad
    |\rho'| \leq C_4.
\]

Set $Y' := Y + \mathrm{Im}(b)$ and define $\psi : A_{Y'} \to \C$ by
\[
    \psi(x+iy) := x + iy + \rho(Y' - y)\,E(x).
\]
Note $\psi(x+1+iy) = \psi(x+iy)+1$ since $E$ is $1$-periodic.

\medskip

\noindent\textit{Boundary behavior of $\psi$.}
\begin{itemize}[leftmargin=2em]
    \item For $y = Y'$: $\rho(0) = 1$, so $\psi(x+iY') = x + iY' + E(x)$.
    \item For $y \leq Y' - \delta$: $\rho(Y' - y) = 0$, so $\psi(x+iy) = x+iy$.
\end{itemize}

\noindent\textit{Verification of the top boundary.} Since $F_0(x + iY) = x + iY + b$, setting $w = x+iY+b$:
\begin{align*}
    E(\mathrm{Re}(w)) = E(x + \mathrm{Re}(b)) &= \td{f}(x + iY) - (x + iY + b),
\end{align*}
so
\[
    \psi(F_0(x+iY)) = \psi(x+iY+b) = x+iY+b + E(x+\mathrm{Re}(b)) = \td{f}(x+iY).
\]

\subsubsection{The Full Interpolation}

Define $F : A_Y \to \C$ by
\[
    F := \psi \circ F_0.
\]

\noindent Note the following properties:
\begin{itemize}[leftmargin=2em]
    \item $F(x+iy)$ is smooth (as a composition of smooth maps).
    \item At $y = 0$: $F(x) = \psi(\td{g}(x)) = \td{g}(x)$, since $\td{g}(x) \in \R$ and $\psi$ is the identity on the real line.
    \item At $y = Y$: $F(x+iY) = \psi(F_0(x+iY)) = \td{f}(x+iY)$, as verified above.
    \item Periodicity: $F(z+1) = F(z)+1$, since both $\psi$ and $F_0$ satisfy this property.
\end{itemize}

Thus $F$ is the required interpolation between $\td{g}$ and $\td{f}|_{y=Y}$.

\subsection{Quasiconformality of $F$}

\subsubsection{Beltrami Coefficient of $\psi$}

Write $E(x) = E_1(x) + iE_2(x)$. Then $\psi(x+iy) = u + iv$ with
\[
    u = x + \rho(Y'-y)E_1(x), \qquad v = y + \rho(Y'-y)E_2(x).
\]
% Computing partial derivatives:
% \begin{align*}
%     u_x &= 1 + \rho(Y'-y)E_1'(x), & u_y &= -\rho'(Y'-y)E_1(x), \\
%     v_x &= \rho(Y'-y)E_2'(x), & v_y &= 1 - \rho'(Y'-y)E_2(x).
% \end{align*}
Therefore:
\begin{align*}
    \pz\psi &= 1 + \tfrac{1}{2}\rho(Y'-y)E'(x) + \tfrac{i}{2}\rho'(Y'-y)E(x), \\
    \pzb\psi &= \tfrac{1}{2}\rho(Y'-y)E'(x) - \tfrac{i}{2}\rho'(Y'-y)E(x).
\end{align*}
Using the bounds $|E(x)| \leq C_1 e^{-2\pi Y}$, $|E'(x)| \leq C_3 e^{-2\pi Y}$, and $|\rho'| \leq C_4$:
\[
    |\pzb\psi| \leq C_6 e^{-2\pi Y}, \qquad |\pz\psi| \geq 1 - C_7 e^{-2\pi Y} \geq \tfrac{1}{2}
\]
for $Y$ sufficiently large. Hence
\[
    |\mu_\psi| = \left|\frac{\pzb\psi}{\pz\psi}\right| \leq C_8 e^{-2\pi Y}.
\]

\subsubsection{Beltrami Coefficient of $F_0$}

Write $b = b_1 + ib_2$. Then $F_0(x+iy) = u + iv$ with
\[
    u = x + \left(1-\tfrac{y}{Y}\right)(d+\eta(x)) + \tfrac{y}{Y}b_1, \qquad
    v = \tfrac{y}{Y}(Y+b_2).
\]
One computes:
\begin{align*}
    \pzb F_0 &= \tfrac{1}{2}\!\left(1-\tfrac{y}{Y}\right)\!\eta'(x) + \tfrac{i}{2Y}(b-d) - \tfrac{i}{2Y}\eta(x), \\
    \pz F_0 &= 1 + \tfrac{1}{2}\!\left(1-\tfrac{y}{Y}\right)\!\eta'(x) + \tfrac{i(d-b)}{2Y} + \tfrac{i}{2Y}\eta(x).
\end{align*}
Using $|\eta(x)|, |\eta'(x)| \leq C\varepsilon$ a.e.:
\[
    |\pz F_0| = 1 + O(\varepsilon) + O\!\left(\tfrac{1}{Y}\right), \qquad
    |\pzb F_0| = O(\varepsilon) + O\!\left(\tfrac{1}{Y}\right),
\]
so
\[
    |\mu_{F_0}| = O\!\left(\varepsilon + \tfrac{1}{Y}\right).
\]

\subsubsection{Conclusion}

Choose $Y$ large enough (depending on $\varepsilon$) so that $O(1/Y) = O(\varepsilon)$. Then:
\[
    |\mu_\psi| = O(\varepsilon), \qquad |\mu_{F_0}| = O(\varepsilon).
\]
Hence, $F = \psi \circ F_0$ is $(1+O(\varepsilon))$-quasiconformal.

\subsection{$F$ is a homeomorphism}

\subsubsection{$F_0$ is a Homeomorphism onto $A_{Y'}$}

Separating real and imaginary parts:
\[
    \mathrm{Re}(F_0(x+iy)) = x + \left(1-\tfrac{y}{Y}\right)(d+\eta(x)) + \tfrac{y}{Y}b_1,
\]
\[
    \mathrm{Im}(F_0(x+iy)) = \tfrac{y}{Y}(Y+b_2).
\]

\noindent\textit{Injectivity on horizontal lines.} If $F_0(x_1+iy) = F_0(x_2+iy)$, comparing real parts gives
\[
    (x_1 - x_2) + \left(1-\tfrac{y}{Y}\right)(\eta(x_1) - \eta(x_2)) = 0.
\]
The map $x \mapsto x + (1-y/Y)\eta(x)$ has derivative $1 + (1-y/Y)\eta'(x) \geq 1 - C\varepsilon > 0$ for small $\varepsilon$, so it is strictly increasing, forcing $x_1 = x_2$.

\medskip

\noindent\textit{Injectivity across heights.} We have
\[
    \frac{\partial}{\partial y}\mathrm{Im}(F_0(x+iy)) = 1 + \frac{b_2}{Y} > 0
\]
for $Y$ sufficiently large. So the imaginary part is strictly increasing in $y$, and distinct horizontal lines map injectively to distinct heights. Together, these give global injectivity.

\medskip

\noindent\textit{Surjectivity.} As $y$ varies from $0$ to $Y$, the imaginary part varies continuously from $0$ to $Y + b_2 = Y'$; by the intermediate value theorem, every height in $[0, Y']$ is achieved. For fixed height, the real part covers all of $\R$, since $\td{g}$ is a homeomorphism. Thus $F_0 : A_Y \to A_{Y'}$ is a bijection, and since it is a smooth bijection with a positive Jacobian (as $|\mu_{F_0}| < 1$), it is a diffeomorphism onto $A_{Y'}$.

\subsubsection{$\psi$ is Injective}

Let $\phi(z) := \psi(z) - z = \rho(Y'-y)E(x)$. Then:
\[
    |\partial_x\phi| = |\rho(Y'-y)\,E'(x)| \leq C_3 e^{-2\pi Y},
\]
\[
    |\partial_y\phi| = |\rho'(Y'-y)\,E(x)| \leq C_1 C_4\, e^{-2\pi Y},
\]
so $\phi$ is Lipschitz with constant $Ce^{-2\pi Y}$ for some $C > 0$.

Now suppose $\psi(z_1) = \psi(z_2)$. Then
\[
    |z_1 - z_2| = |\phi(z_2) - \phi(z_1)| \leq Ce^{-2\pi Y}|z_1 - z_2|.
\]
For $Y$ large enough, $Ce^{-2\pi Y} < 1$, which forces $z_1 = z_2$. Hence $\psi$ is injective. Since $\psi$ is also a smooth map with positive Jacobian (as $|\mu_\psi| < 1$), it is a diffeomorphism onto its image.

\medskip

Therefore $F = \psi \circ F_0$ is a homeomorphism from $A_Y$ onto its image.

\subsection{Assembling the Map}

Now define the map $\overline{\Phi} \colon \HH \to \HH$ by
\[
  \overline{\Phi}(z) =
  \begin{cases}
    F(z)         & \text{if } \im(z) \leq Y, \\
    \tilde{f}(z) & \text{if } \im(z) \geq Y.
  \end{cases}
\]
These two definitions agree on the line $\{\im(z) = Y\}$ by construction. Since
both $F$ and $\tilde{f}$ satisfy $F(z+1)=F(z)+1$ and $\td f(z+1)= \td f(z) +1$, we have $\overline{\Phi}(z+1) = \overline{\Phi}(z) + 1$, and hence, the map $\overline{\Phi}$ descends to a well-defined map
$\Phi \colon U \to \hat{U}$.

This map $\Phi$ is $(1+O(\varepsilon))$-quasiconformal and satisfies
$\Phi\big|_{\alpha \cup \beta} = g$.

Combining the maps $\Phi: U \to \hat U$, $h_i \circ f_i^R : R_i \to R_i'$, $f_j^P: P_j \to \hat S_j$ (for $i=1,2,\dots, N$ and $j=1,2,\dots,3m$), we obtain the following lemma, which is analogous to
Lemma~4.22 and Lemma 4.23 of Gupta \cite{gupta2014asymptoticity}. The proof follows verbatim (since the ``problematic" regions at the center of the ideal triangles where the quasiconformal distortion is not close to 1, are on the compact part of the surface away from the punctures). We omit the proof here. 

\begin{lemma}
\label{lem:map_of_grafted_surface}
There exists $T > 0$ such that for all $t > T$, there is a quasiconformal
homeomorphism $f \colon X_t \to \hat{X}_t$ such that the quasiconformal distortion
is $1 + O(\varepsilon)$ away from finitely many simply connected subsets
$K_1, K_2, \ldots, K_m \subset X_t$ of diameter $O(\ln(1/\varepsilon))$ in the
Thurston metric. Moreover, each subset $K_j$ is contained in a simply connected
disk $D_j$ of diameter at least $1/\varepsilon^4$, and each of the annulus regions $D_j \setminus K_j$ has modulus greater than $\frac{2}{3\pi}\ln(1/\eps)$.
\end{lemma}

We have the following lemma:

\begin{lemma}[Corollary 4.26 of Gupta \cite{gupta2014asymptoticity}]
    \label{lem:extending_qc_maps}
    Let $\Sigma, \Sigma'$ be two homeomorphic Riemann surfaces. Let $f: \Sigma \to \Sigma'$ be a quasiconformal map and $K \subset D \subset \Sigma$ be concentric embedded disks such that:
    \begin{enumerate}[label=\roman*)]
        \item The modulus of the annulus $D \setminus K$ is at least $\frac{2}{3\pi}\ln(1/\eps)$
        \item $f$ is $(1+\eps)$-quasiconformal on $\Sigma \setminus K$.

        Then there is a quasiconformal map $g: \Sigma \to \Sigma'$ such that $f|_{\Sigma \setminus D} = g|_{\Sigma \setminus D}$ and $g$ is almost conformal on $D$.
    \end{enumerate}
    
\end{lemma}

We now apply Lemma \ref{lem:extending_qc_maps} to obtain an almost conformal
map $\overline{I} \colon X_t \to \hat{X}_t$ for all $t$ sufficiently large. The
proof of Theorem~\ref{thm:asymptotic} now follows in exactly the same way as the
proof of Proposition~4.1 of Gupta \cite{gupta2014asymptoticity}:

\begin{proof}[Proof of Theorem 1.1]

Recall that we have obtained an almost conformal map $\overline{I} \colon X_t \to \hat{X}_t$ by assembling the maps on the (grafted) rectangles $R_i$ (Lemma \ref{lem:mapping_Rectangle}), the pentagons $P_j$ (Lemma \ref{lem:mapping_Pentagon}), and the cusp neighborhood $U$ (Section 4.2-4.6), and then applying the quasiconformal correction (Lemma \ref{lem:extending_qc_maps}). Now we show that $\{ \hat X_t \}_{t \ge 0}$ is a Teichm\"uller ray based at $\hat X_1$ in the direction of $\ld$:

$\hat X_t$ carries a horizontal foliation (the image of the horocyclic foliation) and a vertical foliation, which is measure-equivalent to $t\ld$. So $\hat X_t$ can be obtained from $\hat X_1$ by scaling the lengths of the leaves of the horizontal foliation on $\hat X_1$ by a factor of $t$, and keeping the vertical foliation fixed. This is conformally equivalent to scaling the horizontal foliation by a factor of $\sqrt{t}$ and the vertical foliation by a factor of $1/\sqrt{t}$. Hence, for $t>0$, $\hat X_t$ lies on the Teichm\"uller ray determined by $\hat X_1$ and $\ld$.

Since the choice of $\eps >0$ was arbitrary, the grafting ray based at $X=X_1$ determined by $\lambda$ is asymptotic to the Teichm\"uller ray based at $Y= \hat{X_1}$ determined by $\lambda$.
\end{proof}

\vspace{5mm}

\textbf{Proof of Corollary \ref{thm:density_grafting}}. 
From the work of Masur \cite{masur1982interval} and Veech \cite{veech1986teichmuller}, for closed surfaces, Teichm\"uller geodesic flow is ergodic (see Masur \cite{masur1980dense} for explicit examples). Later, Veech \cite{veech1990moduli} extended the ergodicity result to the moduli space of punctured surfaces. As a consequence, for almost every $Z_0 \in \Tg$, the Teichm\"uller ray based at $Z_0$ determined by $\ld$ is dense in $\Mg$ for almost every $\ld \in \ML$. Fix such a ``good" basepoint $Z_0 \in \Mg$.

They also proved that almost every $\ld \in \ML$ is uniquely ergodic. Since almost every lamination is maximal, we have a full-measure set of maximal, uniquely ergodic laminations for which the Teichm\"uller ray based at $Z_0$ is dense. For any such $\ld$ in this full-measure set that is compactly supported, by Theorem \ref{thm:asymptotic}, the grafting ray determined by $(X,\ld)$ is asymptotic to a Teichm\"uller ray determined by $(Y,\ld)$. 

By the result of Masur \cite{masur1980uniquely}, any two Teichm\"uller rays in the direction of a uniquely ergodic lamination are asymptotic. In particular, the Teichm\"uller rays determined by $(Y,\ld)$ and $(Z_0,\ld)$ are asymptotic. Hence, by the triangle inequality, the grafting ray $(X,\ld)$ is asymptotic to the Teichm\"uller ray $(Z_0,\ld)$, which projects to a dense set in $\Mg$. Consequently, the projection of the grafting ray $(X,\ld)$ is dense in $\Mg$. \qed

%--------------------------------------------------------------------

\section{Density of the grafting ray for a complex projective surface}

\subsection{Approximating $t\ld$ with a multicurve}

Before moving on to general complex projective structures, we state the following lemma, which is analogous to Lemma 6.19 of Gupta \cite{gupta2014asymptoticity} and the proof is verbatim. We briefly mention the key points. 

\begin{lemma}
\label{lem:final_approx}
    Let $X$ and $\ld$ be as in Section 4. There exists a multicurve $\gamma_t$ on $X$ such that for sufficiently large $t$, we have $\dT (\gr_{2\pi t \lambda} X, \gr_{2\pi \gamma_t} X) < \eps$.
    
\end{lemma}

   \textit{Key points:} We retain the same notation from the last section. Let $w_1,w_2,\dots ,w_N$ be the weights on the train track $\Te$ given by $\lambda$, i.e., $w_i$ is the transverse measure of the rectangle $R_i$ with respect to $\lambda$. Then there are positive integer weights $\bar k_1, \dots, \bar k_N$ on the branches $R_1,\dots, R_N$ satisfying the switch conditions, and the following relation:
    \[ |tw_i -\bar k_i| < (3m+1)D    
    \]
    for each $1\le i \le N$, for some universal constant $D >0$. Let $\gamma_t$ be the multicurve corresponding to the weight-vector $(\bar k_1, \dots, \bar k_N)$. Hence, we have that $[\gamma_t] \to [\lambda]$ in $\mathcal{PML}$ as $t \to \infty$. Since $\mathcal{PML}$ is compact (see Canary-Epstein-Green \cite{CanaryEpsteinGreen1987}), up to passing to a subsequence, the geodesic representatives of $\gamma_t$ converge to $\lambda$ in Hausdorff topology. Thus, there exists $T_1>0$ such that for all $t> T_1$, $\gamma_t$ is contained in $\Te$ (see Section 6.3 of Gupta \cite{gupta2014asymptoticity}).

    Now, grafted rectangles on $\gr_{2\pi t\gamma}X$ are mapped almost conformally to corresponding grafted rectangles on $\gr_{2\pi \gamma_t}$. The complementary regions of $\Te$ are isometric since they are unaffected by grafting. These maps combine to give an $\eps$-almost conformal map from $\gr_{2\pi t\gamma}X$ to $\gr_{2\pi \gamma_t}$. Thus, $\dT (\gr_{2\pi t \lambda} X, \gr_{2\pi \gamma_t} X) < \eps$ (see the proof of Lemma 6.19 of Gupta \cite{gupta2014asymptoticity}).

\subsection{Proof of Theorem \ref{thm:holonomy_fiber}}

From Proposition 3.10 of \cite{ghosh2025meromorphic}, we now know that Thurston coordinates exist even for punctured surfaces, i.e., given any projective structure $C$ on a punctured surface $S$, there is a hyperbolic structure $X$ on $S$ and a measured lamination $L$ on $X$, where at most finitely many leaves of $L$ go to the punctures, such that $C$ is obtained by grafting $X$ along $L$. Fix a complex projective structure $C$ such that it is given by $C=(X,L)$, where $L$ is compactly supported. As usual, denote by $X_0$ a compact subsurface of $X$, obtained by removing small horocyclic neighborhoods of the punctures such that $L$ is supported on $X_0$. 

The proof of Proposition \ref{thm:general_case} is identical to that of Theorem 1.3 in Baba-Gupta \cite{baba2015holonomy}. We briefly give the sketch of the proof below.

Let $K$ be one-third of the length of the shortest essential geodesic loop on $X$. Then we have the following lemmas  analogous to Lemma 3.4 and Lemma 3.5 of Baba-Gupta \cite{baba2015holonomy}.

\begin{lemma}
    Let $\lambda$ be a compactly supported geodesic lamination on $X$. For every $\eps >0$, there is an $(\eps, K)$-nearly straight fat train track $T$ carrying $\ld$ on $X$.
\end{lemma}

See \cite{Baba_2015} for more details. The proof is constructive and relies solely on local data in a small neighborhood of the support of the lamination. Since the neighborhood also lies in a compact region away from the punctures, the same proof follows in our case.

\begin{lemma}
\label{lem:Same_train_track}
    If $X,L,K$ are as defined above, then for any $\eps >0$, there is a neighborhood $U$ of $L$ in $\mathcal{ML}_0$ (the space of compactly supported measured laminations) such that for every $M$ in $U$, there is an $(\eps,K)$-nearly straight train track on $X$ carrying both $L$ and $M$.
\end{lemma}

\begin{utheorem}[Proposition \ref{thm:general_case}]
    Let $C$ be a complex projective surface given by $C=(X,L)$ in the Thurston coordinates, where $L$ is compactly supported. For every $\eps>0$, if a measured lamination $M$ on $X$ is sufficiently close to $L$ in $\mathcal{ML}$, then for every sufficiently large $t>0$, there is an admissible multicurve $N$ on $C$, such that,
    \[ \dT(\gr_{2\pi N}(C),\gr_{2\pi tM}(X)) < \eps 
    \]
    
\end{utheorem}

The proof proceeds verbatim as in Theorem 1.3 of \cite{baba2015holonomy}. We indicate the main idea of the proof. 

\textit{Outline of the proof}.

Similar to Theorem \ref{thm:asymptotic}, this problem reduces to constructing a marking preserving $(1+O(\eps))$ quasiconformal map from $\gr_{2\pi N}(C)$ to $\gr_{2\pi tM}(X)$. Instead of decomposing the hyperbolic surface into rectangles with small hyperbolic widths and pentagons with a fixed Euclidean width, we lift the train track neighborhood to the projective surface and consider the Euclidean metric on the train track introduced earlier. We then map the grafted train track on the projective surface $\Gr_{2\pi N}(C)$ to the corresponding grafted train track on the projective surface $\Gr_{2\pi tM}(X)$, and glue them suitably along the boundary with the natural isometry between the complementary regions.

From Lemma \ref{lem:Same_train_track}, there exists an $(\eps, K)$-nearly straight train track $T$ on $X$ carrying both $L$ and $M$. Let $\mathcal{L}$ denote the circular measured lamination on $C$ that descends to $L$ by the collapsing map $\kappa : C\to X$. By Theorem \ref{thm:circular_traintrack}, there exists an $(\eps, K)$-nearly circular train track $\mathcal{T}$ on $C$ carrying $\mathcal{L}$ such that $\T$ is admissible (see Definition \ref{def:admissible_traintrack}) and descends to $T$, up to $\eps$-small homotopies of horizontal edges. Similarly, on the projective surface $C_t := \Gr_{2\pi tM}(X)$, we have an $(\eps,K)$-nearly circular train track $T_t$ that descends to $T$.

Same as in the proof of Lemma \ref{lem:final_approx} (and Lemma 6.17 of Gupta \cite{gupta2014asymptoticity}), we have a multicurve $N$ on $C$ carried by $\T$ such that the weights of $N+L$ and $tM$ are $D$-close on each branch.

Since $N$ is a multicurve carried by the admissible fat train track $\ct$ on $C$, $N$ is admissible and $\Gr_{2\pi N}(C)$ makes sense. In particular, we can consider the subsurface $\Gr_N(|\ct|)$ obtained by grafting the fat train $\T$ along $N$ with weights $2\pi$. Essentially, along each leaf of $N$ in a branch $\mathcal{R}$ (endowed with the canonical Euclidean metric) of $\ct$, we are inserting Euclidean strips of length $2\pi$. Note that the grafted branch $\Gr_{2\pi N}(\mathcal{R})$ is supported on the same round cylinder on $\CP$. Let $C_N := \Gr_{2\pi N}(C)$ and $\mathcal{T}_N $ denote the fat train track obtained by grafting $\ct$ along $N$. It follows that $\mathcal{T}_N$ is $(\eps,K)$-nearly circular. 

Finally, the global $(1+\epsilon)$-quasiconformal map $C_N \to C_t$ is assembled in three stages:
\begin{itemize}
    \item \textbf{Step 1:} Since all the grafted part is trapped inside the train tracks $\ct_N$ and $T_t$, the complements $C_N \setminus \ct_N$ and $C_t \setminus T_t$ are purely hyperbolic, and are isometric to $X \setminus T$. Hence, there is an isometry $\psi:C_N \setminus \ct_N \to C_t \setminus T_t $.
    \item \textbf{Step 2:} For $t$ sufficiently large, there are $(1+\eps)$- bilipschitz maps from the branches of $\ct_N$ to the corresponding branches of $T_t$ which are glued with small modifications by M\"obius translations and smooth interpolations, yielding a $(1+\eps,H)$-bilipschitz map $\phi: \ct_N \to T_t$ (for some $H>0$). 
    \item \textbf{Step 3:} Finally, $\phi$ is post-composed with a linear interpolation map in a collar neighborhood of $\partial T_t$ so that it glues seamlessly with $\psi$ along $\partial \ct_N$, producing the desired $(1+\eps)$-quasiconformal map $C_N \to C_t$.
\end{itemize}
\qed

\begin{remark}
    All the calculations in Step-2 are taking place on the compact part of the surface, while the punctures are handled by the hyperbolic isometry in Step-1. The gluing of Step-3 is also happening inside the compactly supported fat train tracks. That's why the whole proof of Baba-Gupta follows verbatim.
\end{remark}

Once we have Theorem \ref{thm:density_grafting} and Proposition \ref{thm:general_case}, the proof of Theorem \ref{thm:holonomy_fiber} is quite straightforward.

\begin{proof}[Proof of Theorem \ref{thm:holonomy_fiber}]
    We have a projective structure $C$ on $S$ with given holonomy $\rho: \pi_1(S) \to \PSL(2,\C)$, and $C=(X,L)$ where $L$ is compactly supported. Since maximal, uniquely ergodic, compactly supported lamination have full measure in the space of compactly supported laminations $\mathcal{ML}_0$, by lemma \ref{lem:Same_train_track}, we can get a maximal, uniquely ergodic, compactly supported lamination $M$, a nearly straight fat train track $T$ on $X$, such that $T$ carries both $M$ and $L$. 

    Fix any $Y \in \Mg$. Since the projection of $\{ \gr_{tM} X ~|~ t\ge 0 \} $ is dense in $\Mg$, for any fixed $\eps >0$, there exists a sequence of times $t_i \to \infty$ such that $d_{\ct}( \pi(\gr_{2\pi t_iM}(X)), Y) < \eps/2$. 

    By Proposition \ref{thm:general_case}, there exist multicurves $N_i$ such that $d_{\ct}(\gr_{2\pi N_i}(C), \gr_{t_iM}(X)) < \eps/2$.
    By combining these, we get $d_{\ct}(\gr_{2\pi N_i}(C), Y) < \eps$. Since $\Gr_{2\pi N_i}(C)$ has the same holonomy as $C$, $\Gr_{2\pi N_i}(C) \in \mathcal{P}_{\rho}$. Thus, the holonomy fiber $\mathcal{P}_{\rho}$ is dense in $\Mg$.

\end{proof}

In fact, as mentioned in Remark \ref{rem: fixed_structure}, the set $\mathcal{P}_{\rho}^\circ$ of projective structures that are obtained by $2\pi$-grafting $C$ along multicurves, is dense in $\Mg$. We state the version for hyperbolic surfaces below, which is a direct generalization of Theorem 1.4 of Gupta \cite{gupta2014asymptoticity}.

\begin{corollary}
    Let $\mathcal{S}$ be the set of integer-weighted multicurves on $\Sg$. For any $X \in \Tg$, the set of integer graftings $\{ \pi( \gr_{2\pi \gamma}X) ~|~ \gamma \in \mathcal{S} \}$ is dense in $\Mg$.

\end{corollary}

\begin{proof}
    Any hyperbolic surface can be thought of as a projective surface obtained by grafting the surface along the empty set, which is compactly supported. From the proof of the previous theorem, for any $Y \in \Mg$ and $\eps >0$, there exists a multicurve $\gamma$ such that $\dT(\gr_{2\pi \gamma}(X),Y) < \eps$. 
\end{proof}

\subsection{What if we allow grafting along arcs?}

Suppose $C=(X,L)$ where $L$ is a lamination consisting of a compactly supported sublamination and finitely many arcs joining punctures. If we try to follow the same technique of finding a common $\eps$-thin fat train track $T$ that carries $L$ and a compactly supported generic lamination $\ld$, we will get the same density result for this general version as well. But it is not always possible to find an arbitrarily thin train track that contains $L$ as well as a compactly supported lamination. In fact, we have the following lemma. 

\begin{lemma}
    Let $X$ be a punctured hyperbolic surface, $\alpha$ be a simple geodesic arc joining two punctures $p,q$ (not necessarily distinct), and $X_0 \subset X$ be any compact subsurface with $\alpha ~\cap~ \text{int}(X_0) \neq \emptyset$. There exists $\epsilon >0$ such that if $\ell$ is any simple geodesic line with $d_H (\alpha \cap X_0, \ell \cap X_0) < \epsilon$, then $\ell$ also has $p,q$ as its endpoints. (Here $d_H$ denotes the Hausdorff distance.) 
\end{lemma}

\begin{proof}
    Assume that for the sake of contradiction that for any $\epsilon >0$, there is such a compactly supported $\ell(\epsilon)$ such that $d_H (\alpha \cap X_0, \ell(\epsilon) \cap X_0) < \epsilon$ . Pick any point $x_0$ in the interior $\text{int}(X_0)$ on $X_0 \cap \alpha$. Then there exists a sequence of geodesic lines $\ell_n$ such that $\ell_n \cap X_0$ converges to $\alpha \cap X_0$ in a small neighborhood of $x_0$.
    Let $v_0 = (\alpha(0),\alpha'(0)) \in T^1 X$ be a unit tangent vector to $\alpha$ at $x_0$. Since the unit tangent bundle of $\alpha \cap X_0$ is compact, up to passing to a subsequence $v_n=(\ell_n(0),\ell_n'(0)) \to v_0$ in $T^1X$.

     Note that if $\gamma$ is a simple geodesic entering a small enough cusp neighborhood $U$ of a puncture, then it cannot escape that neighborhood $U$. We can identify $\td X$ with $\HH^2$, assume that the puncture corresponds to $\infty$, and the stabilizer is generated by the parabolic element $z \mapsto z+1$. Let $U$ is taken to be contained in the horoball $B := \{ \mathrm{Im}(z) > 1 \}$. Take a lift $\td \gamma$ of $\gamma$. If $\td \gamma$ is a vertical line in $\HH^2$, its one endpoint is $\infty$, and it stays inside $U$ forever. If $\td \gamma$ is a Euclidean semicircle of radius $R$ centered at $c \in \R$, the Euclidean semicircle of radius $R$ centered at $c+1$ is also a lift of $\gamma$. Since $\td \gamma$ enters $\td U \subset B$, we have $R > 1$. But then the two semicircles would intersect, which contradicts the fact that $\gamma$ is simple.

    By continuous dependence of ODEs on initial conditions over a fixed compact interval $[-T,T]$, for any small neighborhood $U_q$ of $q$, we can pick $T$ large enough so that $\ell_n(T)$ enters $U_q$. Since each  $\ell_n$ is simple, once they enter $U_q$, they cannot escape that neighborhood.  
    Consequently, $q$ is one of its endpoints, and similarly, the other endpoint is $p$, which leads to a contradiction. This completes the proof. 
\end{proof}

Hence, we cannot force an arc and a compactly supported lamination to be contained in an arbitrarily thin train track neighborhood. Without such a train track, we cannot ensure admissibility of loops. In fact, as we shall see in the next subsection, there may not be any admissible loops.

%-------------------------------------------------------------------

\subsection{Spherical cone metrics}

A spherical cone metric on a punctured surface naturally admits a projective structure as it comes with a maximal atlas of charts into $\mathbb{S}^2$ with transition maps in $\SO(3) \subset \PSL(2,\C)$. 

\begin{proposition}
    There is no admissible loop on a projective surface $S$ induced by a spherical cone metric.
\end{proposition}

\begin{proof}
    Let $\ell$ be an admissible loop. If $\rho: \pi_1(S) \to \PSL(2,\C)$ is the holonomy map, we must have $\rho (\ell)$ loxodromic. But as we have discussed earlier, $\rho(\pi_1(S)) \subset \SO(3)$, which is a contradiction. 
\end{proof}

As mentioned in Remark \ref{rem: fixed_structure} and proved in Section 4, we illustrated a set of projective structures $\mathcal{P}_{\rho}^\circ$ with dense projection in $\Mg$ , where the developing map is fixed near the punctures. But this is not the case in general. We describe below a space of projective structures with fixed developing map near the punctures, whose projection to $\Mg$ is not dense.

 Let $S$ be the 2 dimensional sphere with 4 punctures. Let $\operatorname{\mathcal{M}\!Sph}_{0,4}(\vartheta)$ be the moduli space of spherical metrics on $S_{0,4}$ with the singularities of angles $2\pi \cdot \vartheta = (2\pi\theta_1, 2\pi\theta_2,2\pi\theta_3,2\pi\theta_4)$.
 
 We have the forgetful map $F_{0,4,\vartheta}: \operatorname{\mathcal{M}\!Sph}_{0,4}(\vartheta) \to \mathcal{M}_{0,4} $ that sends the spherical surface to its underlying Riemann surface. 

 See Section 1.1 of Mondello-Panov\cite{mondello2019spherical} for the definition of the \textit{non-bubbling parameter} $\text{NB}_{\vartheta} (S,x)$, where $x$ is the set of punctures/marked points on $S$. 

 Choose $\vartheta =(3/2, 3/2, 3/2, \eps)$, where $\eps = 10^{-5}$. Note that $\eps < \frac{1}{16}e^{-2\pi}$. Thus, the hypothesis of Theorem B of Mondello-Panov\cite{mondello2019spherical} holds true for $m=1 =m_1=m_2=m_3, \eps = 10^{-5}$, and we have the image of $F_{0,4,\vartheta}: \operatorname{\mathcal{M}\!Sph}_{0,4}(\vartheta) \to \mathcal{M}_{0,4} $ has at least 3 connected components. Therefore, it is not surjective. 

 Since $$\chi (S) + \sum_{i=1}^4 (\pm \theta_i) = -2 \pm 3/2 \pm 3/2 \pm 3/2 \pm \eps ~ \in \{ 2.5 \pm \eps ,-0.5 \pm \eps,-3.5 \pm \eps,-6.5 \pm \eps \}, $$
 none of which is an even integer, from Remark 1.6 of Mondello-Panov\cite{mondello2019spherical}, we have that $\text{NB}_{\vartheta} (S,x) > 0$. Now, from Theorem E of the same paper, we have that the forgetful map $F_{0,4,\vartheta}$ is proper; hence, the image of $F_{0,4,\vartheta}$ must be closed. Since we have already concluded that $F_{0,4,\vartheta}$ is not surjective, the image cannot be dense. Therefore, we conclude that the image of $\operatorname{\mathcal{M}\!Sph}_{0,4}$ in $\mathcal{M}_{0,4}$ under the forgetful map is not dense.

%--------------------------------------------------------------------

\section{Generalization of Goldman's theorem:}

Recall that we only consider a complete, finite-area hyperbolic metric on the punctured surface $S$, and any $\CP$-structure on $S$ can be described by a developing map $f:\td S \to \CP$ and a holonomy map $\rho: \pi_1(S) \to \PSL(2,\C)$. In this section, we generalize Goldman's theorem (see Theorem C of \cite{goldman1987projective}) to punctured surfaces: 

\subsection*{Proof of Theorem \ref{thm:Goldman}}

The proof follows the general strategy of Baba's proof of Goldman's theorem (see \cite{baba2020thurston}), with the additional steps of carefully handling the arcs joining the punctures, the possible parabolic elements appearing in $\mathrm{Im}(\rho)$, and giving a self-contained argument verifying that the bending weights are integer multiples of $2\pi$.

Fix a $\CP$-structure on $C$ on $S$ with Fuchsian holonomy $\rho$. Then, from Proposition 3.10 of Ghosh-Gupta \cite{ghosh2025meromorphic}, there is a unique hyperbolic structure $X$ on $S$ and a unique measured lamination $L$ on $X$ such that $C$ is obtained by grafting $X$ along $L$. Here, at most finitely many leaves of $L$ have a puncture as one of their ends (Generalization of Thurston's parametrization theorem). We prove in steps that $L$ consists of closed curves and arcs joining punctures with their weights being multiples of $2\pi$.

\begin{lemma}
\label{lem:minimal_parts_are_compactly_supported}
    If $\ell$ is a leaf of $L \in \mathcal{ML}$ and one end of it goes to a puncture, then the other end also goes to a puncture (possibly the same).
\end{lemma}

\begin{proof}
    Suppose not, and the other end is dense in some irrational component of the lamination. Then there exists a transverse arc $\alpha$ that cuts $\ell$ infinitely many times. Since the leaf is isolated at a cusp, it must carry an atomic measure, say $c>0$. But then the measure induced on $\alpha$ is at least $\sum_{i=1}^{\infty}c = \infty$, which is absurd. Hence, the components of $L$ are closed geodesics, irrational minimal sublaminations, and arcs joining punctures. 
\end{proof}

Recall that, for any projective structure $C$ on $S$, we have the bending map/ pleated surface map $\beta: \HH^2 \to \HH^3$, which (roughly speaking) bends the universal cover of the hyperbolic surface $X$ along the leaves of $L$ with the bending angle being the weights of the leaves (see \cite{dumas2009complex} and \cite{baba2020thurston}). Recall that $\beta$ is $\rho$-equivariant, 1-Lipschitz, and is an isometry on the leaves of $\td L$. Let $\Ld$ denote the limit set of $\text{Im}(\rho)$, which is a round circle in $\CP$. In this proof, up to conjugation, we assume  that $\Ld = \mathbb{RP}^1 \subset \CP$.

\begin{lemma}
\label{lem:image_of_leaves_are_geodesics}
    Let $\td L$ denote the measured lamination on $\HH^2$, which is the lift of $L$ to the universal cover $\td X \cong \HH^2$. If $\beta: \HH^2 \to \HH^3$ is the corresponding bending map of the Thurston parametrization $C =(X,L)$, then for every leaf $\ell$ of $L$, $\beta |_{\td \ell}$ is a geodesic connecting different points of $\Ld$.
\end{lemma}

\begin{proof}

\textbf{Case 1:} Let $\ell$ be a closed curve, and $\gamma \in \pi_1(S)$ be the corresponding hyperbolic deck transformation. For any lift $\td \ell$ of $\ell$, $\beta( \td \ell)$ is a geodesic in $\HH^3$, which is preserved by $\rho(\gamma)$ (since $\beta(\td \ell) = \beta(\gamma \cdot \td \ell) = \rho(\gamma) \cdot \beta(\td \ell)$). Since $\pi_1(S)$ is torsion-free and $\rho$ is a discrete, faithful representation, $\rho(\gamma)$ can neither be elliptic nor the identity. So $\rho(\gamma)$ is loxodromic, and the endpoints of $\beta(\td \ell)$ are the fixed points of $\rho(\gamma)$, which lie on $\Ld$.

\textbf{Case 2:} Let $\ell$ be a compactly supported non-periodic leaf of $L$, and $\td \ell$ be a lift of $\ell$ in $\HH^2$. As we have established in Lemma \ref{lem:minimal_parts_are_compactly_supported}, $\ell$ cannot have one end going to a puncture; therefore, it is compactly supported. There exists a sequence of simple closed geodesics $\ell_i$ on $X$ such that $\ell_i \to \ell$ as $i \to \infty$ in the Hausdorff topology.

Let $\td \al$ be a lift of an arbitrary simple closed geodesic $\al$ in $X$ (note that $\al$ is an essential, non-peripheral curve). If $\gamma$ is the corresponding hyperbolic deck transformation, then again we have $\beta(\td \al)$ is preserved by $\rho(\gamma)$ since  $\beta(\td \al) = \beta(\gamma \cdot \td \al) = \rho(\gamma) \cdot \beta(\td \al)$. Since $\pi_1(S)$ is torsion-free and $\rho$ is a discrete, faithful representation, $\rho(\gamma)$ can neither be elliptic nor the identity. If $\rho(\gamma)$ is loxodromic, then $\beta( \td \al)$ is a quasi-geodesic (bounded Hausdorff distance away from the axis of $\rho(\gamma)$), whose endpoints are the fixed points of $\rho(\gamma)$. If $\rho(\gamma)$ is parabolic, choose a compact fundamental segment $I \subset \td \al$ (the segment of $\td \al$ joining $y$ to $\gamma \cdot y$ for some $y\in \td \al$). Now $K= \beta(I) \subset \HH^3$ is compact since $\beta$ is continuous. If $p \in \partial \HH^3$ is the fixed point of $\rho(\gamma)$, then we have $\beta(\gamma^n \cdot I) = \rho(\gamma)^n \cdot K \to \{ p\}$ as $n \to \pm \infty$, and hence the endpoints of $\beta(\td \alpha)$ are $p \in \Ld$. Therefore, in all cases, the endpoints of $\beta(\td \al)$ lie in $\Ld$.

For each $i \in \mathbb{N}$, we can choose a lift $\td \ell_i$ of $\ell_i$ to $\HH^2$ such that $\td \ell_i \to \td \ell$ uniformly on compact sets as $i \to \infty$, which implies that $\beta|_{\td \ell_i}$ converges to $\beta_{\td \ell}$ uniformly on compact sets. Now from Proposition 4.1 of \cite{Baba_2015}, it follows that the endpoints of $\beta|_{\td \ell_i} $ converge to the endpoints of $\beta|_{\td \ell}$ in $\CP$. Since the endpoints of $\beta|_{\td \ell_i} $ are in $\Ld$, and $\Ld$ is a closed subset of $\CP$, we can conclude that the endpoints of $\beta|_{\td \ell}$ are also in $\Ld$.

\textbf{Case 3:} Let $\ell$ be an arc on $S$ joining the punctures $p_1,p_2$ (not necessarily distinct). Let $\td \ell$ be a lift of $\ell$ to $\HH^2$ with endpoints $x_1,x_2 \in \partial\HH^2$. Let $x_i$ be the fixed point of the parabolic isometry $\gamma_i \in \pi_1(S)$, for $i=1,2$. 

Take a sequence $z_n$ in $\td \ell$ such that $z_n \to x_1$. We know that $\beta$ is an isometry on $\td \ell$, and $\beta|_{\td \ell}$ is a geodesic in $\HH^3$. Since $\gamma_1$ is parabolic, we have that $d_{\HH^2} (z_n , \gamma_1 \cdot z_n) \to 0$. Since $\beta$ is 1-Lipschitz and $\rho$-equivariant, we have, 
\[ 
d_{\HH^3}(\beta(z_n), \rho(\gamma_1)\cdot \beta(z_n)) = d_{\HH^3}(\beta(z_n), \beta(\gamma_1 \cdot z_n)) \le d_{\HH^2} (z_n , \gamma_1 \cdot z_n) \to 0
\]

Therefore, $\rho(\gamma_1)$  cannot be loxodromic. Since $\rho$ is discrete and faithful, $\rho(\gamma_1)$ is also neither elliptic nor the identity. Thus, $\rho(\gamma_1)$ is a parabolic element of $\PSL(2,\C)$. Let $y_1$ denote the unique fixed point of $\rho(\gamma_1)$. Then, $\beta(z_n) \to y_1$, and $y_1$ is one endpoint of $\beta(\td \ell)$. Similarly, we get that the fixed point of $\rho(\gamma_2)$, say $y_2$, is the other endpoint of $\beta(\td \ell)$. Obviously $y_i \in \Ld$, and hence the conclusion follows.      
\end{proof}

\begin{corollary}
\label{cor:Sharing_same_plane}
    For each stratum $\sigma$ of $(\HH^2,\td L)$, if $D_{\sigma} \subset \td C$ is the maximal disk whose core corresponds to $\sigma$, then its ideal points $\partial_{\infty}D_{\sigma}$ are contained in the limit set $\Ld$.
    
\end{corollary}

\begin{proof}[Proof of Theorem \ref{thm:Goldman}]
As mentioned before, given a $\CP$-structure $C$ on $S$ with Fuchsian holonomy, due to Proposition 3.10 of \cite{ghosh2025meromorphic}, we have a complete finite-area hyperbolic surface $X$ and measured lamination $L \in \mathcal{ML}(X)$ such that $C = \Gr_{L}X$.  

Following \cite[Proposition 5.3]{baba2020thurston}, we first show that $L$ contains no irrational minimal sublamination. Assume for the sake of contradiction that $L$ contains an irrational minimal sublamination $N$. It must be compactly supported due to Lemma \ref{lem:minimal_parts_are_compactly_supported}. Note that the transverse measure is continuous in a neighborhood of $|N|$ (the support of $N$) in $X$, and the leaves of $N$ are not isolated. Let $e$ be a leaf of $N$ which is an edge on the boundary of a two-dimensional stratum $\sigma$. There is a sequence of strata $\sigma_1,\sigma_2, \dots, \sigma_n,\dots$ of $\HH^2 \setminus \td L$, such that $\sigma_i$ converges to $e$. Note that $\beta(\sigma_i)$ has at least 3 ideal points, which lie in a round circle in $\CP$. Let $H,H_1,\dots,H_n,\dots$ denote the supporting oriented hyperbolic planes of $\beta(\sigma), \beta(\sigma_1),\dots,\beta(\sigma_n),\dots$, respectively, in $\HH^3$. If $\angle (A,B)$ denotes the dihedral angle between two planes $A,B$ (when they intersect), we have, $0 < \angle (H,H_i) \to 0$ as $i \to \infty$. Thus, the ideal points of $\beta(\sigma)$ and $\beta(\sigma_i)$ cannot be contained in a single round circle if $i$ is sufficiently large. But this contradicts Corollary \ref{cor:Sharing_same_plane} (Here, $\Ld$ is the round circle $\mathbb{RP}^1 \subset \CP$. Hence, $L$ consists of only closed curves and arcs. 

Fix a leaf $\ell$ of $L$, and a lift $\td \ell$. It must be an isolated leaf. Let $\sigma_1,\sigma_2$ be components of $\HH^2 \setminus \td L$ adjacent along the leaf $\td \ell$. Let $H_1, H_2$ be the oriented supporting planes of $\beta(\sigma_1), \beta(\sigma_2)$, respectively. Since the ideal points of $\sigma_1$ and $\sigma_2$ must lie in the round circle $\Ld = \mathbb{RP}^1$, the angle between $H_1$ and $H_2$ must be a multiple of $\pi$.

Consider $\tau_0 := H_{\Ld}/\mathrm{Im}(\rho)$, where $H_{\Ld} \subset \HH^3$ is the plane bounded by $\Ld$ (i.e., the equatorial plane). Then we have a (orientation-preserving and marking-preserving) quasiconformal map $X \to \tau_0$, which lifts to a $\rho$-equivariant quasiconformal map $\beta_0:\td X = \HH^2 \to H_{\Ld}$. It further extends to an orientation-preserving homeomorphism $\partial_{\infty}\beta_0: \partial \HH^2 \to \Ld$. For any 2-stratum $\sigma \subset \td X \setminus \td L$, $\beta_{\sigma} := \beta|_{\sigma} : \sigma \to H_{\Ld}$ is an isometric embedding, and induces a well-defined map $\partial_{\infty}\beta_{\sigma} :\partial_{\infty} \sigma \to \Ld$ from the ideal points of $\sigma$ into $\Ld$. For any boundary leaf $\td m$ of $\sigma$ covering a leaf $m$ of $L$, we verify that $\partial_{\infty}\beta_{\sigma}$ agrees with $\partial_{\infty}\beta_0$ on the endpoints of $\td m$:

\begin{itemize}
    \item If $m$ is a closed leaf, then $\td m$ is the axis of a hyperbolic deck transformation $\gamma \in \pi_1(S)$. For any $z \in \td m$, $\rho$-equivariance gives $\beta(\gamma^n \cdot z) = \rho(\gamma)^n \cdot \beta(z)$ and $\beta_0(\gamma^n \cdot z) = \rho(\gamma)^n \cdot \beta_0(z)$ for all $n \in \mathbb{Z}$. Letting $n \to +\infty$ and $n \to -\infty$ shows that both $\partial_\infty \beta_\sigma$ and $\partial_\infty \beta_0$ map the attracting and repelling fixed points of $\gamma$ to those of the loxodromic isometry $\rho(\gamma)$, respectively. ($\rho(\gamma)$ is loxodromic since it fixes (as a set) the geodesic $\beta(\td m)$ and it can't be elliptic or the identity as mentioned before.)

    \item If $m$ is an arc, then the ideal endpoints $x_1, x_2 \in \partial \HH^2$ of $\td m$ are the unique fixed points of peripheral parabolic deck transformations $\gamma_1, \gamma_2 \in \pi_1(S)$. By Case 3 of Lemma \ref{lem:image_of_leaves_are_geodesics}, $\partial_\infty \beta_\sigma(x_i)$ is the unique fixed point $y_i \in \Ld$ of the parabolic isometry $\rho(\gamma_i)$. Likewise, for any $z \in \td X$, we have $\gamma_i^n \cdot z \to x_i$ and $\beta_0(\gamma_i^n \cdot z) = \rho(\gamma_i)^n \cdot \beta_0(z) \to y_i$ as $n \to \infty$, so $\partial_\infty \beta_0(x_i) = y_i$ for $i = 1, 2$.
\end{itemize}

The endpoints of the boundary leaves of $\sigma$ provide at least three ideal points $a,b,c \in \partial \HH^2$. Since $\partial_{\infty} \beta_{\sigma} = \partial_{\infty} \beta_0$ on $\{ a,b,c \}$, and $\partial_{\infty}\beta_0$ is orientation-preserving, $\partial_{\infty} \beta_{\sigma}$ must be orientation-preserving, and hence, $\beta_{\sigma}$ is orientation preserving.

Now, $\sigma_1, \sigma_2$ are components of $\HH^2 \setminus \td L$ adjacent along the leaf $\td \ell$ of $\td L$, and $H_1,H_2$ are their support planes, respectively. Since $\beta_{\sigma_1}$ and $\beta_{\sigma_2}$ are orientation-preserving, the orientations of $H_1$ and $H_2$ agree with the orientation of $H_{\Ld}$, and hence with each other. Therefore, the bending angle across $\td \ell$ must be a multiple of $2\pi$. Thus, the weight on any leaf of $L$, is a multiple of $2\pi$. Because every leaf of $L$ is isolated and carries a $2\pi$-multiple weight, the orientation-preserving isometric embeddings $\beta_{\sigma_1}$ and $\beta_{\sigma_2}$ glue isometrically across every leaf $\td{\ell}$, so $\beta : \td X \to H_\Ld$ is a global $\rho$-equivariant isometry; hence $X \cong \tau_0 = \HH^2 / \mathrm{Im}(\rho)$. For each leaf $\ell$ of $L$, let the weight be $2\pi n_{\ell}$. Then $C$ is obtained by grafting the Fuchsian structure $X = \HH^2 / \mathrm{Im}(\rho)$ along the lamination $L$ with weights $2\pi n_{\ell}$ on the leaves.

\end{proof}

%--------------------------------------------------------------------

\bibliographystyle{ieeetr}
\bibliography{citation}

\end{document}